\documentclass[11pt]{amsart}

\usepackage{enumitem}
\usepackage[dvipsnames]{xcolor}
\usepackage{bbold}
\usepackage{csquotes}

\theoremstyle{plain}
\newtheorem{theorem}{Theorem}[section]
\newtheorem{proposition}{Proposition}[section]
\newtheorem{corollary}{Corollary}[section]
\newtheorem{lemma}{Lemma}[section]
\newtheorem{definition}{Definition}[section]

\theoremstyle{remark}
\newtheorem{remark}{Remark}[section]

\newtheorem{example}{Example}[section]

\renewcommand{\d}[1]{\ensuremath{\operatorname{d}\!{#1}}}

\newcommand{\RR}{\mathbb{R}}
\newcommand{\CC}{\mathbb{C}}
\newcommand{\NN}{\mathbb{N}}
\newcommand{\U}{\mathcal{U}}
\newcommand{\V}{\mathcal{V}}
\newcommand{\F}{\mathcal{F}}
\newcommand{\E}{\mathcal{E}}
\newcommand{\M}{\mathcal{M}}

\newcommand{\Hcal}{\mathcal{H}}
\newcommand{\A}{\mathcal{A}}
\newcommand{\fX}{\mathfrak{X}}
\newcommand{\fB}{\mathfrak{B}}

\newcommand{\LL}{\mathcal{L}}
\newcommand{\ind}{\mathbb{1}}
\newcommand{\eps}{\varepsilon}

\DeclareMathOperator{\cpct}{Cap}
\DeclareMathOperator{\diverg}{div}

\begin{document}
	\title[Order properties and capacities]{Order properties of generalized nonlinear forms and associated capacities}
	
	\author[M. Hinz]{Michael Hinz$^1$}	
	\address{$^1$ Bielefeld University, Faculty of Mathematics, Postfach 100131, 33501 Bielefeld, Germany}
	\email{mhinz@math.uni-bielefeld.de}
	
	\author[J. Struwe]{Julia Struwe$^2$}
	\address{$^2$ Bielefeld University, Faculty of Mathematics, Postfach 100131, 33501 Bielefeld, Germany}
	\email{jstruwe@math.uni-bielefeld.de}
	
	\thanks{$^1$, $^2$ Research supported by the DFG International Research Training Group 2235 ''Searching for the regular in the irregular: Analysis of singular and random systems'' and by the DFG CRC 1283 \enquote{Taming uncertainty and profiting from randomness and low regularity in analysis, stochastics and their applications}. }

	\begin{abstract} 
We study operators of generalized parabolic type which are the sum of a (nonlinear) monotone operator and a linear perturbation. An example is the sum of a $p$-Laplace operator for $p\in [2,\infty)$ over a bounded domain and a fractional derivative in time. Our study extends the framework of bilinear generalized forms in \cite{Sta}. We introduce (non-bilinear) order preserving generalized forms and (non-bilinear) generalized Dirichlet forms and show that the resolvent operators of such forms satisfy the order preserving property and the sub-Markov property, respectively. We consider excessive functions and introduce capacities via reduced functions and outer approximation.
\end{abstract}
	
	
	\maketitle
	\setcounter{tocdepth}{1}
	\tableofcontents
	
	\section{Introduction}

The topic of this article is, roughly speaking, nonlinear operators of parabolic type, understood in the variational sense, and associated capacities. A prototype example is the parabolic $p$-Laplace operator with $p\geq 2$,
\begin{equation}\label{E:plap}
u\mapsto -\diverg(|\nabla u|^{p-2}\nabla u)+\partial_t u.
\end{equation}
Capacities associated with \eqref{E:plap} were studied in \cite{AvKuuPar, DronPorrPrig, Kinnu, MorSche} with the $p$-Laplace operator $u\mapsto -\diverg(|\nabla u|^{p-2}\nabla u)$ considered on Euclidean domains. See also \cite{Saraiva1984, Saraiva1985}.

In a more general context of abstract non-bilinear forms, studies of nonlinear operators (in space, i.e., without additional time derivative), including operators of $p$-Laplace type, were provided in \cite{BenilanPicard1979, Beu, BiroliVernole2005, ChillHauerKennedy2016, CipGri, HohJacob2004, Jost1997, Toelle2010Thesis}, partially based on earlier work \cite{CalMon, Calvert1975potential, KenmochiMizuta1974, MizutaNagai1977}. Recently this stream of literature has gained further momentum \cite{BBR, BrigatiHartarsky2024, BrigSchia2025, Clau, Kuwae2024, Puchert2025, SchmidtZimmermann2025}, and the introduction of nonlinear Markov processes \cite{BarRehRoe2026, barbu2025leibenson, RehmeierRoeckner2025, beznea2026regularization} in the sense of McKean \cite{mckean1966class} raises additional interest in this direction. Order properties of the forms or associated semigroups or resolvents are discussed in the
majority of these works. Capacities are studied in \cite{BBR, Beu, BiroliVernole2005, Clau, HohJacob2004, KenmochiMizuta1974, SchmidtZimmermann2025}.

Capacities for parabolic operators, such as \eqref{E:plap} in the linear case $p=2$, were introduced in \cite{lanconelli1973, Watson1978} in a classical sense and in \cite{Pierre1983} within the context of parabolic variational theory \cite{LMa}. A corresponding adaptation of abstract bilinear (Dirichlet) form methods \cite{BouHir, FOM, MOvR, DF, MR2, Osh} was provided by Stannat's theory of generalized Dirichlet forms \cite{Sta}. The operators considered there are sums of generators of (generally non-symmetric) coercive closed bilinear forms $\mathcal{A}$ in space and certain linear operators $-\Lambda$, which are treated as linear perturbations. Choosing $\Lambda$ to be minus the first derivative in time, the linear parabolic setting appears as a special case. Stannat provided a suitable discussion of positivity and contraction properties, introduced capacities and constructed associated Markov processes. Items of a related stochastic analysis were studied in \cite{Trutnau2000}.

In this article we provide a nonlinear extension of the framework in \cite{Sta} through replacing the linear generators of the forms $\mathcal{A}$ by operators $M$ of monotone type. These operators $M$ are viewed in the variational sense in the context of a  Gelfand triple $\V\subset \Hcal \cong \Hcal'\subset \V'$. The pivotal Hilbert space $\mathcal{H}$ is of the form $L^2(I, L^2(X, m))$, where $(X, \fX, m)$ is a $\sigma$-finite measure space and $I\subset\mathbb{R}$ is a time interval. As in \cite{Sta}, we add a linear perturbation $-\Lambda$. Under suitable (standard) conditions, the operator $E:= M-\Lambda$, considered from a natural domain $\mathcal{F}\subset \V$ into $\V'$, is bounded on bounded sets. We call $\E$, defined by $\E(u,v):= {}_{\V'}\langle E u,v\rangle_\V$ for all $u\in\F, v\in \V$, a \emph{generalized form}, see Definition \ref{def:genF}. Known results \cite{LRDaS2018} ensure the existence of a unique associated family of nonlinear resolvent operators.

We show that the generalized form $\E$ is \emph{order preserving}, cf. Definition \ref{def:genOPform}, if and only if the associated resolvent operators $G_\lambda, \lambda>0,$ are order preserving, Proposition \ref{leResOP}. The notion of order preservation for forms we use is a parabolic variant of $T$-monotonicity as introduced in \cite{BreStamp} and studied in \cite{BenilanPicard1979, BiroliVernole2005, CalMon, Calvert1972taccretive, BrigSchia2025}. In Proposition \ref{leRessubMarkov} we show a similar result for the sub-Markov property: The form $\E$ is a \emph{generalized Dirichlet form} in the sense of  Definition \ref{def:genDF} below if and only if the associated resolvent operators are sub-Markov. We then turn to excessive functions for generalized forms $\E$, which we discuss in terms of the resolvent operators $G_\lambda^1$ associated with the \enquote{shifted} operator $E_1:=E+I$ and its generalized form $\E_1$, see \eqref{E:Elambda} and Definition \ref{D:E1excess}. In the case that $\E$ is order preserving and an additional condition on $\Lambda$ are satisfied, we provide an equivalent criterion for functions to be \emph{$\E_1$-excessive}, Proposition \ref{le:Glambdapurepotential}. Order preservation alone is sufficient for the existence of the $\E_1$-reduced function $e_h$ to an appropriate given obstacle function $h\in \mathcal{H}$, see Lemma \ref{L:minimal} and Theorem \ref{prop:hexc}. This existence result uses \cite[Theorem 1]{CaFEwRMR}, which itself is based on \cite{Mok}. To finally introduce capacities, we assume that $X$ is a Polish space,  $m$ a $\sigma$-finite Borel measure with full support and $\E$ is order preserving. We use a similar definition as in \cite{Sta}: For fixed strictly positive $\varphi\in \Hcal$, we choose
$h:= G_1 \varphi$. Given an open set $ U\subset I\times X$, we define $\cpct_\varphi(U):= (h_U,\varphi)_\Hcal$, where $h_U$ is the  $\E_1$-reduced function to the obstacle $h\mathbf{1}_U$. We then define the capacity of a general set by outer approximation. See Definition \ref{defCap}.

To our knowledge, this is the first systematic generalization of the method in \cite{Sta} to a nonlinear situation. One advantage of this approach is that the operator $\Lambda$ does not necessarily have to be the usual first order derivative in time. A particular example to which our results apply is the operator 
\[u\mapsto -\diverg(|\nabla u|^{p-2}\nabla u)+\partial^\beta_t u,\] 
where $p\geq 2$, $0<\beta<1$, and $\partial^\beta_t$ is the Caputo fractional derivative in time of order $\beta$ (for functions with initial value zero). A major motivation for our article  comes from the recent probabilistic results on nonlinear Markov processes \cite{beznea2026regularization}. It is suspected that the type of definition of capacities used here will be particularly suitable to connect to hitting probabilities.

In Section \ref{S:prelim} we describe our basic setup, including the conditions on $M$ and $\Lambda$. In Sections \ref{S:OP} and \ref{S:SM} we discuss order preservation and the sub-Markov property. Excessive functions and capacities are studied in Section \ref{sec:excfctandcap}. A number of examples is provided in Section \ref{S:Ex}, proofs and complements are collected in Section \ref{S:Proofs}.

\section*{Acknowledgements} 
The results of this work are based on the second author's PhD thesis \cite{Struwe2027}. We like to thank Michael R\"ockner and Marcel Schmidt for helpful discussions.

\section{Preliminaries}\label{S:prelim}
Let $(X, \fX, m)$ with $X\neq \emptyset$ be a $\sigma$-finite measure space such that the real Hilbert space $H:= L^2(X,\fX,m)$ is separable. We write $( \cdot,\cdot)_H$ and $\|\cdot\|_H$ for the scalar product and norm in $H$. Let $V\subset H$ be a reflexive Banach space with norm $\|\cdot \|_V$, dense in $H$ and continuously embedded into $H$. We write $V'$ and $\|\cdot\|_{V'}$ for the topological dual of $V$ and its norm, and we denote the corresponding dual pairing by ${}_{V'}\langle\cdot,\cdot\rangle_V$. The space $V'$ is separable, therefore also $V$ is separable.
If $u\in H$ and $v\in V$, then ${}_{V'}\langle u, v\rangle_V=(u,v)_H$.

Let $I=[0,\infty)$ or $I=[0,T]$ with $0<T<\infty$, let $\nu$ denote the restriction of the one-dimensional Lebesgue measure to $I$ and let  $1<p<\infty$. Given a separable and reflexive Banach space $(B,\|\cdot\|_B)$, we write $L^p(I,B)$ for the Banach space of all $\nu$-classes of measurable functions $u:I\rightarrow B$ for which $\|u\|_{L^p(I,B)}:=\big(\int_I\|u \|^p_B \d \nu\big)^{1/p}<\infty$. It is well known that $L^p(I,B)$ is again a reflexive and separable Banach space. 

Clearly $\mathcal{H}:= L^2(I,H)$ is a separable Hilbert space, and we denote its scalar product by $(\cdot,\cdot)_{\Hcal}$. The intersection $\V:=L^p(I, V)\cap L^2(I, H)$, endowed with the norm 
\[\|u\|_{L^p(I, V)\cap L^2(I, H)}:= \max(\|u\|_{L^p(I, V)}, \|u\|_{L^2(I, H)}),\] 
is a reflexive Banach space \cite[Lemma 2.3.1, Theorem 2.7.1]{BeLoef}. It is a dense and continuously embedded subspace of $\Hcal$. The topological dual of the space $\mathcal{V}$ is $\mathcal{V}'=L^{p/(p-1)}(I, V')+ \mathcal{H}$ with norm
\[\|u\|_{\V'}=\inf_{u=u_0+u_1}\left\{\|u_0\|_{L^{p/(p-1)}(I, V')}+\|u_1\|_\mathcal{H}\ |\ u_0\in L^{p/(p-1)}(I, V'), u_1\in \mathcal{H}\right\}\]
\cite[Theorem 2.7.1]{BeLoef}, also a reflexive Banach space. It is quickly seen that $\mathcal{V}'$ is separable, therefore also $\V$ is separable.
We write ${}_{\mathcal{V}'}\langle\cdot,\cdot\rangle_{\mathcal{V}}$ for the dual pairing. If $u\in \mathcal{H}$ and $v\in \mathcal{V}$, then ${}_{\mathcal{V}'}\langle u, v\rangle_{\mathcal{V}}=(u,v)_{\mathcal{H}}$.

\begin{remark}\label{rem:GelfandTriple}\mbox{}
\begin{enumerate}
\item[(i)] Both $V\subset H \cong H'\subset V'$ and $\mathcal{V}\subset \mathcal{H} \cong \mathcal{H}'\subset \mathcal{V}'$ are Gelfand triples.
\item[(ii)] If $I=[0,T]$ and $p\geq 2$, then $\V=L^p(I, V)$ and $\V'=L^{p/(p-1)}(I, V')$.
\end{enumerate}
\end{remark}

Clearly also $(I\times X,\fB(I)\otimes\fX, \nu\times m)$, with $\fB(I)$ denoting the Borel $\sigma$-algebra on $I$, is a $\sigma$-finite measure space, and $L^2(I\times X, \fB(I)\otimes\fX, \nu\times m)$ is separable. It is well known \cite[Theorem II.10]{ReSi1} that there is a unique Hilbert space isomorphism
	\begin{align}\label{def:iso}
		\iota:L^2(I\times X, \fB(I)\otimes\fX, \nu\times m)\rightarrow \mathcal{H}
	\end{align}
	such that for any $u \in L^2(I\times X, \fB(I)\otimes\fX, \nu\times m)$ we have $\iota(u)(t)=u(t,\cdot)$ for $\nu$-a.e. $t\in I$, seen as equalities in $H$. 
In fact, we can choose a measurable representative $\tilde{u}$ of $u$ and, for any $t\in I$, let $v(t)\in H$ denote the $m$-equivalence class of $\tilde{u}(t,\cdot)$ and finally define $\iota(u)\in \mathcal{H}$ to be the $\nu$-equivalence class of $v:I\to H$. We say that $v(t)\geq 0$ if $\tilde{u}(t,\cdot)\geq 0$ $m$-a.e. and that $\iota(u)\geq 0$ if $v(t)\geq 0$ for $\nu$-a.e. $t\in I$. This makes $\mathcal{H}$ a Banach lattice and $\iota$ a Riesz isomorphism. In particular,
\begin{equation}\label{E:understand} 
\text{$\iota(u)\geq 0$ in $\mathcal{H}$ if and only if $u\geq 0$ holds $\nu\times m$-a.e. on $I\times X$.}
\end{equation}
For simplicity we suppress $\iota$ from notation in what follows.

We consider an operator
\begin{equation}\label{E:Mmap}
M:\mathcal{V}\to\mathcal{V}',
\end{equation}
generally nonlinear, and use the notation $(M,\V)$. Depending on the particular result, we later require it to satisfy some of the following standard \cite{Show} conditions:
\setlist[enumerate,1]{start=0}
\begin{enumerate}[label=(M\arabic*), ref=M\arabic*]
\item\label{M0} $M0=0$,
\item\label{M1} $M$ is \emph{hemicontinuous}, that is, for all $u,v,w\in \V$ the map \[\tau\mapsto  {_{\V'}}\langle M(u+\tau v), w\rangle{_\V}\] 
is continuous in $\tau \in \mathbb{R}$,
\item\label{M2} $M$ is \emph{monotone}, that is, for all $u,v\in \V$ we have \[{_{\V'}}\langle M u -M v,u-v\rangle{_\V} \geq 0.\]
\item\label{M3} For all $\lambda>0$, the operator $M_\lambda:=\lambda M+I$ is \emph{coercive} in the sense that 
\[\lim_{\|u\|_{\V}\to\infty}\frac{ {}_{\V'}\langle M_\lambda u,u\rangle_\V}{\|u\|_\V}=\infty,\]
\item\label{M4} $M$ is \emph{bounded on bounded sets} in the sense that for any nonempty $\U \subset \V$,
\[\sup_{v\in \U}\|v\|_{\V}<\infty\quad \text{implies}\quad \sup_{v\in \U}\|M v\|_{\V'}<\infty.\]
\end{enumerate}

Property  \eqref{M0} can be omitted if one replaces $M$ by $M-M0$. At some occasions below it is convenient to replace \eqref{M3} by the condition 
\setlist[enumerate,1]{start=3}
\begin{enumerate}[label=(M\arabic*$^\ast$), ref=M\arabic*$^\ast$]
\item\label{M3star} For all $\lambda>0$ and  all $u_0\in \V$ we have 
\begin{equation}\label{E:M3star}
\lim_{\|u\|_{\V}\to\infty}\frac{ {}_{\V'}\langle M_\lambda u,u-u_0\rangle_\V}{\|u\|_\V}=\infty.
\end{equation}
\end{enumerate}
Obviously \eqref{M3star} implies \eqref{M3}. Actually, both conditions are equivalent if also \eqref{M2} holds, see Lemma \ref{L:M3equivalence} below.

\begin{remark}\label{rem:Mcoerclform}
If $(\A,\V)$ is a  coercive closed form \cite[Definition I.2.4]{DF} on $\mathcal{H}$ and ${}_{\V'}\langle M u,\cdot \rangle_\V:= \A(u,\cdot )$ for all $u\in \V$, then $M$ is linear and \eqref{M0}--\eqref{M4} hold.
\end{remark}

We follow \cite{Sta} and consider, in addition to $(M,\V)$, an unbounded linear operator $(\Lambda, D(\Lambda, \Hcal))$ on $\Hcal$. We will assume that 
\setlist[enumerate,1]{start=1}
\begin{enumerate}[label=(D\arabic*), ref=D\arabic*]
\item\label{D1} $(\Lambda, D(\Lambda,\Hcal))$ generates a $C_0$-semigroup of contractions on $\Hcal$ such that it leaves $\V$ invariant and its restriction to $\V$ is again a $C_0$-semigroup.
\end{enumerate}

\begin{remark}\mbox{}
\begin{enumerate}
\item[(i)] The condition in \eqref{D1} that the semigroup is contractive implies that
\begin{equation}\label{E:contract}
(\Lambda u,u)_\Hcal\leq 0, \quad u\in D(\Lambda,\Hcal).
\end{equation}
\item[(ii)] The infinitesimal generator of the semigroup restricted to $\V$ is the part of $\Lambda$ in $\V$ \cite[Theorem 4.5.5]{Paz}. Its domain is
	\[D(\Lambda,\V)=\{u\in D(\Lambda, \Hcal)\cap \V\ |\ \Lambda u\in \V\},\]
clearly dense in $\V$. 
\end{enumerate}
\end{remark}

Since $D(\Lambda,\V)$ is dense in $\V$ and contained in $D(\Lambda,\Hcal)\cap\V$, also $D(\Lambda,\Hcal)\cap\V$ is dense in $\V$. The operator 
\begin{equation}\label{E:restrict}
\Lambda: D(\Lambda, \Hcal)\cap\V\rightarrow\V'
\end{equation}
is known to be closable; this can be seen following the proof of \cite[Lemma I.2.3]{Sta}. 
\begin{equation}\label{E:lambda}
\text{We denote the closure of \eqref{E:restrict} by $(\Lambda, \F)$.}
\end{equation} 
Clearly $\F$, endowed with the graph norm $\|u\|_\F=\|u\|_\V+\|\Lambda u \|_{\V'}$,  $u\in \F$,
is a Banach space, continuously and densely embedded into $\V$.

 Similarly to the proof of \cite[Lemma I.2.5]{Sta} one can show that $D(\Lambda,\V)$ is a dense subset of $\F$ and that 
		\begin{align}\label{inequ:Lambdauu}
			{}_{\V'}\langle \Lambda u,u\rangle_\V\leq 0,\quad  u\in\F.
		\end{align}

If $(M,\V)$ is as in \eqref{E:Mmap}, $(\Lambda, D(\Lambda, \Hcal))$ satisfies \eqref{D1} and  $(\Lambda,\F)$ is as in \eqref{E:lambda}, then 
\begin{equation}\label{E:E}
E:=M-\Lambda
\end{equation}
defines a map $E:\F\to\V'$. If in addition \eqref{M0} and \eqref{M2} hold, then by \eqref{inequ:Lambdauu}
\begin{align}\label{inequ:Euu}
		{}_{\V'}\langle E u,u\rangle_\V\geq 0,\quad u\in \F.
	\end{align}

\begin{definition}\label{def:genF}
			Suppose that $(M,\V)$ satisfies \eqref{M0}, \eqref{M1}, \eqref{M2}, \eqref{M3} and \eqref{M4}. Let $(\Lambda, D(\Lambda, \Hcal))$ be a linear operator on $\Hcal$ satisfying \eqref{D1} and let $(\Lambda,\F)$ be as in \eqref{E:lambda}. Then we call 
			\begin{align}\label{E:formE}
				\E(u,v):={}_{\V'}\langle E u,v\rangle_\V, \quad u\in\F,\ v\in \V,
			\end{align}
			the \emph{generalized form} associated with the operator $E$ in \eqref{E:E}. 
		\end{definition}

Note that in general the form \eqref{E:formE} is nonlinear in the first component.

\begin{remark}\mbox{}
\begin{enumerate}
\item[(i)] Definition \ref{def:genF}, and also later definitions, fix properties of the operator $E$ as in \eqref{E:E}. However, in order to connect to the existing literature \cite{Beu, MOvR, DF, Sta}, we refer to $E$ in the context of a dual pairing \eqref{E:formE} as a form. This differs from the notions of convex forms in \cite{BrigSchia2025, CipGri, Clau} based on the case of (quadratic) forms in \cite{BouHir,FOM}. The operator $E$ can be understood as generalization of a (single-valued) subdifferential of a convex functional \cite{BenilanPicard1979, BiroliVernole2005, KenmochiMizuta1974}.
\item[(ii)] Definition \ref{def:genF} may be viewed as a generalization of (the first part of) \cite[Definition I.2.9]{Sta}.
\end{enumerate}
\end{remark}

Now let the hypotheses of Definition \ref{def:genF} be satisfied, let $E$ be as in \eqref{E:E} and $\mathcal{E}$ the associated generalized form.
Given $\lambda>0$, we write $E_\lambda:= \lambda (M-\Lambda)+ I$ and 
\begin{equation}\label{E:Elambda}
\E_\lambda(u,v):= \lambda \E(u,v)+(u,v)_\Hcal, \quad u\in\F,\ v\in \V.
\end{equation}
Also $\E_\lambda$ is a generalized form. Indeed, \eqref{M0}--\eqref{M4} remain valid for $\lambda M+I$ and $\lambda\Lambda$ satisfies \eqref{D1}. 

For any $\lambda>0$ and $f\in \V'$ there is an element $W_\lambda f$ of $\F$ such that 
\begin{equation}\label{E:resW}
E_\lambda W_\lambda f= f. 
\end{equation}
This follows from \cite[Thm. 2.3]{LRDaS2018} and its proof. Moreover, this element $W_\lambda f$ of $\F$ is uniquely determined. Indeed, by \eqref{M2} and \eqref{inequ:Lambdauu} for all $u,v\in \F$
\begin{equation}\label{E:resest}
{}_{\V'}\langle E_\lambda u-E_\lambda v,u-v\rangle_\V\geq \|u-v\|_\Hcal^2.
\end{equation}
  The map $f\mapsto W_\lambda f$ is a bijection $W_\lambda:\V'\rightarrow \F$, and $W_\lambda f=0$ if and only if $f=0$. The operator family $(W_\lambda)_{\lambda>0}$ satisfies the \emph{(nonlinear) resolvent equation}
	\begin{equation}\label{eqNLResequation}
		W_\lambda=W_\mu\left(\frac{\mu}{\lambda}I+\left(1-\frac{\mu}{\lambda}\right)W_\lambda\right),\quad  \lambda,\mu>0.
	\end{equation}
	A proof can be found in \cite[Proposition 3.6]{JT}. Restricting the $W_\lambda$ to $\Hcal$, we obtain contractive operators 
	\begin{equation}\label{E:restriction}
	G_\lambda:=W_\lambda|_\Hcal:\Hcal\to\Hcal
	\end{equation} 
	\cite[Prop. 3.7]{JT}. Clearly the resolvent family $(G_\lambda)_{\lambda>0}$ satisfies \eqref{eqNLResequation} with $G_\lambda$ in place of $W_\lambda$, and 
\begin{equation}\label{E:zerotozero}	
	\text{$G_\lambda (u) =0$ if and only if $u=0$.}
\end{equation}

\begin{remark}\label{rem:Glambdastrcont}
The resolvent $(G_\lambda)_{\lambda>0}$ is strongly continuous on $\Hcal$ in the sense that for all $u\in \Hcal$ $\lim_{\lambda\to 0} G_\lambda u=u$ strongly in $\Hcal$, and for all $u\in \F$ we have $\lim_{\lambda\to 0}G_\lambda u= u$ weakly in $\V$. This can be seen using Lemma \ref{L:M3equivalence} below and \cite[Proposition 3.7, Remark 3.5 and Lemma 3.3]{JT}.
\end{remark}

\begin{remark}\label{rem:linearconvention}
If $M$ is linear, then the operators $G_\lambda$, $\lambda>0$, are linear and \eqref{eqNLResequation} is the familiar resolvent equation \[G_\lambda=\frac{\mu}{\lambda}G_\mu+\left(1-\frac{\mu}{\lambda}\right)G_\mu\circ G_\lambda,\qquad \lambda,\ \mu>0.\] 
If we write $\tilde{G}_{\frac{1}{\lambda}}$ for the resolvent operator corresponding to $\tilde{E}_\frac{1}{\lambda}:=E+\frac{1}{\lambda}I$, as usual in the linear theory \cite{DF,ReSi1}, then $G_\lambda=\frac{1}{\lambda}\tilde{G}_{\frac{1}{\lambda}}$.
\end{remark}

\section{Preservation of order}\label{S:OP}

Recall that order relations in $\mathcal{H}$ are understood as in \eqref{E:understand}. Given $u\in\mathcal{H}$, we write 
$u^+:=u\vee 0$ and $u^-:=(-u)\vee 0$.

Our first result, Theorem \ref{thm:OP} below, provides sufficient conditions for the validity of the following kind of order property.
	
	\begin{definition}\label{def:genOPform}  Let $\E$ be a generalized form associated with an operator $E$ as in \eqref{E:formE}.
We call $\E$ \emph{order preserving} if
		\begin{multline}\label{ineq:ordpres}
			\text{$(u-v)^+\in \V$ and ${}_{\V'}\langle E u- E v, (u-v)^+\rangle_\V\geq 0$,\quad  $u,v\in\F$.}
		\end{multline} 
	\end{definition}
	
\begin{remark}\mbox{} 
\begin{enumerate}
\item[(i)] If $\E$ is order preserving as in \eqref{ineq:ordpres}, then it is positivity preserving in the sense that
\begin{equation}\label{E:lincase}
\text{$u^+\in \V$ and ${}_{\V'}\langle E u, u^+\rangle_\V\geq 0$,\quad $u\in\F$.}  
\end{equation}
\item[(ii)] If the operator $M$ in \eqref{E:Mmap} is linear, also $E$ is linear and \eqref{ineq:ordpres} and \eqref{E:lincase} are equivalent.
\end{enumerate}
\end{remark}

Order preservation \eqref{ineq:ordpres} has an immediate consequence for the resolvent. 
	
	\begin{proposition}\label{leResOP}
		Let $\E$ be a generalized form. The form $\E$ is order preserving if and only if the resolvent operators $G_\lambda$, $\lambda>0$, are \emph{order preserving} operators in the sense that
		\begin{equation}\label{E:oporderpres}
		\text{$G_\lambda f\leq G_\lambda g$ for all $f,g\in \Hcal$ with $f\leq g$.}
		\end{equation}
	\end{proposition}
	A proof is given in Section \ref{sec:proofs}.

\begin{remark}\mbox{}
\begin{enumerate}
\item[(i)] If the resolvent operators $G_\lambda$, $\lambda>0$, are order preserving \eqref{E:oporderpres}, then they are positivity preserving, that is 
\begin{equation}\label{E:oppospres}
\text{$G_\lambda f\geq 0$ holds for all $f\in \Hcal$ with $f\geq 0$.}
\end{equation}
\item[(ii)] If the operator $M$ is linear, then \eqref{E:oporderpres} and \eqref{E:oppospres} are equivalent. If, moreover, $M$ is induced by a coercive closed form $\mathcal{A}$ as in Remark \ref{rem:Mcoerclform}, then by \cite[Proposition I.4.4]{Sta} also \eqref{E:lincase} and \eqref{E:oppospres} are equivalent.
\end{enumerate}
\end{remark}

In order to formulate a sufficient condition for a generalized form to be order preserving, we introduce an additional property that the operator $M$ may have:
\setlist[enumerate,1]{start=5}
\begin{enumerate}[label=(M\arabic*), ref=M\arabic*]
\item\label{M5}  For all $u,v\in \V$ we have
\[u^+ \in \V\quad \text{and}\quad {}_{\V'}\langle M(v -u^-)- M v, u + u^-\rangle_{\V} \geq 0.\]
\end{enumerate}	

\begin{remark}
Property \eqref{M5} is a special case of a condition used in \cite{Beu, CalMon}, details are provided in Section \ref{sec:proofs}.
\end{remark}

\begin{theorem}\label{thm:OP}
		Let $\E$ be a generalized form. Assume that $M$ satisfies \eqref{M5} and that
		\begin{align}\label{inequlambdapospres2}
			\text{$(\Lambda u, u^+)_\Hcal\leq 0$,\quad $u\in D(\Lambda, \Hcal)$.}
		\end{align}
		Then $\E$ is order preserving.
	\end{theorem}
	 See Section \ref{sec:proofs} for a proof.

\begin{remark}\label{rem:DOisPP}\mbox{}
\begin{enumerate}
\item[(i)] For the case of linear $M$ as in Remark \ref{rem:Mcoerclform} the result of Theorem \ref{thm:OP} was proved in \cite[Lemma I.4.5]{Sta}.	
\item[(ii)] In our setting it was already shown in \cite[Theorem 3.2]{JT} that certain order properties of $\E$ imply that the resolvent operators are positivity preserving.
\item[(iii)] In their respective frameworks, \cite{BrigSchia2025, CipGri, KenmochiMizuta1975, SchmidtZimmermann2025} show order properties of the form equivalent to the order preserving property of the resolvent or semigroup operators.
\item[(iv)] A sufficient condition for \eqref{inequlambdapospres2} is that $(\Lambda,D(\Lambda, \Hcal))$ is a Dirichlet operator \cite[Definition I.4.1]{Sta},
that is, 
\begin{equation}\label{E:Dirichletop}
(\Lambda u,(u-1)^+)_\Hcal\leq 0,\qquad u\in D(\Lambda, \Hcal). 
\end{equation}
See \cite[Theorem 1.7]{MR2} and \cite[proof of Proposition I.4.7]{Sta}.
\end{enumerate}
\end{remark}

\section{Sub-Markovianity}\label{S:SM}
	
In a similar manner we define sub-Markovian properties.

	\begin{definition}\label{def:genDF}
		Let $\E$ be a generalized form associated with an operator $E$ as in \eqref{E:formE}.
		We call $\E$ a \emph{generalized Dirichlet form} if for all $u,v\in\F$ and $c\geq 0$ we have
				\begin{multline}\label{D2}
					\text{$(u-v-c)^+ \in \V$ and ${}_{\V'}\langle E u-Ev, (u-v-c)^+\rangle_\V\geq 0$.}
				\end{multline}
\end{definition}

\begin{remark}\mbox{}
	\begin{enumerate}
		\item[(i)] For linear $M$ as in Remark \ref{rem:Mcoerclform} Definition \ref{def:genDF} recovers \cite[Proposition I.4.6 and Definition I.4.8]{Sta}, as can be seen using the identity $u-u^+\wedge 1=(u-1)^+-u^-$. (First use $u$ and $0$ in place of $u$ and $v$ and $c=1$ in \eqref{D2}, then $0$ and $u$ in place of $u$ and $v$ and $c=0$, then add both inequalities.) This means in particular that we consider a generalization of semi-Dirichlet forms \cite[Definition I.4.5]{DF}. Conversely, given condition (D2) in [Sta99, Proposition I.4.6], the stated equivalence in \cite[Proposition I.4.6]{Sta} shows that $0\leq \frac{1}{c}(f-g)\leq 1$ implies
			$0\leq \frac{1}{c}(G_\lambda f-G_\lambda g)\leq 1$ for $c>0, \lambda>0$.
			Hence \eqref{eq:SMres} holds, and \eqref{D2} follows from
			Proposition \ref{leRessubMarkov}.   
		\item[(ii)] Obviously condition \eqref{D2} with $c=0$ means that $\E$ is order preserving. 
	\end{enumerate}
\end{remark}

As in the linear case, condition \eqref{D2} is equivalent to the expected behaviour of resolvent operators.

\begin{proposition}\label{leRessubMarkov}
Let $\E$ be a generalized form. Then $\E$ is a generalized Dirichlet form if and only if the resolvent operators $G_\lambda$, $\lambda>0$, are
	\emph{sub-Markovian} operators in the sense that 
	\begin{align}\label{eq:SMres}
		\text{$0\leq G_\lambda f- G_\lambda g\leq c$  for all $f,g\in\Hcal$ and $c\geq 0$ such that $0\leq f-g\leq c$.}
	\end{align}
\end{proposition}

	\begin{remark} For linear $M$ as in Remark \ref{rem:Mcoerclform} and $c=1$ this result corresponds to a part of \cite[Proposition I.4.6]{Sta}. 
	\end{remark}

A proof of Proposition \ref{leRessubMarkov} is provided in Section \ref{sec:proofs} below. It uses one implication in Proposition \ref{leResOP} and the first part of the following statement. Although it is known, we provide a proof for convenience in Section \ref{sec:proofs}.

\begin{lemma}\label{L:standard}
Let $R:\Hcal\to \Hcal$ be a continuous operator. It is sub-Markovian if and only if it is both order preserving and contractive with respect to the $L^\infty$-norm in the sense that for all $f,g\in \Hcal$ such that $f-g\in L^\infty(I\times X,\fB(I)\otimes\fX, \nu\times m)$
\begin{equation}\label{E:inftycontract}
\|R f-R g\|_{L^\infty(I\times X,\fB(I)\otimes\fX, \nu\times m)}\leq \| f-g\|_{L^\infty(I\times X,\fB(I)\otimes\fX, \nu\times m)}.
\end{equation}
\end{lemma}

\begin{remark}
In \cite{BenilanPicard1979, BrigatiHartarsky2024, BrigSchia2025, ChillHauerKennedy2016, CipGri, Clau, Puchert2025, SchmidtZimmermann2025} sub-Markovianity of operators in the nonlinear setting is characterized by a twofold condition. For instance, in \cite{BrigSchia2025},
 order preservation and contractivity with respect to the $L^\infty$-norm are the defining conditions.
\end{remark}

To provide a sufficient condition for the validity of \eqref{D2}, we list yet another condition on $M$:	
	\setlist[enumerate,1]{start=6}
\begin{enumerate}[label=(M\arabic*), ref=M\arabic*]
\item\label{M6}  For all $u,v\in \V$ and $c\geq 0$ we have
\[(u-c)^+\in \V\quad \text{and}\quad {}_{\V'}\langle M(v + u\wedge c)- M v, (u-c)^+\rangle_{\V} \geq 0.\]
\end{enumerate}

\begin{remark}\mbox{}
	\begin{enumerate}
		\item[(i)] For linear $M$ condition \eqref{M6} corresponds to condition (i) in \cite[Theorem I.4.4]{DF}.
		\item[(ii)] Property \eqref{M6} is again a special case of the condition in \cite{Beu, CalMon} (cf. Section \ref{sec:proofs}).
	\end{enumerate}
\end{remark}

Recall that $(\Lambda, D(\Lambda,\Hcal))$ is called a Dirichlet operator if \eqref{E:Dirichletop} holds.

	\begin{theorem}\label{thm:DF}
		Let $\E$ be a generalized form. Assume that $(M, \V)$ satisfies \eqref{M6} and that $(\Lambda, D(\Lambda,\Hcal))$ is a Dirichlet operator. Then $\E$ is a generalized Dirichlet form.
	\end{theorem}
A proof is provided in Section \ref{sec:proofs}.

\begin{remark}
	For linear $M$ as in Remark \ref{rem:Mcoerclform} Theorem \ref{thm:DF} corresponds to \cite[Proposition I.4.7]{Sta}.
\end{remark}

\section{Excessive functions and capacities}\label{sec:excfctandcap}	

We turn to excessive functions and capacities. For our purposes, the following definition seems particularly suitable.	
	
\begin{definition}\label{D:E1excess}
Let $\E$ be a generalized form. Let  $(G_\lambda^1)_{\lambda>0}$ be the resolvent family associated with the generalized form $\E_1$ defined in \eqref{E:Elambda}. We say that $w\in\Hcal$ is \emph{$\E_1$-excessive} if
	\begin{align}\label{inequ1excessive1}
		w\geq 0\quad \text{and}\quad G^1_\lambda w\leq w,\quad\lambda>0.
	\end{align}
\end{definition}

Lemma \ref{lem:1excessive} and Remark \ref{rem:1excessive} show that this definition is in line with other customary variants, in particular with \cite[Subsection 3.3]{SchmidtZimmermann2025}.

\begin{lemma}\label{lem:1excessive}
	Let $\E$ be a generalized form. 
\begin{enumerate}
\item[(i)] The function  
$\lambda\mapsto \mu:=\frac{\lambda}{1+\lambda}$
is a bijection from $(0,+\infty)$ onto $(0,1)$, and for any $w\in \Hcal$ and $\lambda>0$, we have 
\[G^1_\lambda w=G_\mu((1-\mu)w).\]
\item[(ii)] An element $w\in\Hcal$ is $\E_1$-excessive if and only if
\[w\geq 0\quad \text{and}\quad G_\mu((1-\mu) w)\leq w,\quad0<\mu<1.\]
\end{enumerate}
\end{lemma}

\begin{proof} The first claim in (i) is clear. To see the second, note that $v=G^1_\lambda w$ is equivalent to $w=(1+\lambda)v+\lambda E v$, which, rewritten as $(1-\mu)w=\frac{w}{1+\lambda}=v+\mu E v$, is obviously equivalent to $v=G_\mu((1-\mu)w)$. Item (ii) is now immediate.
\end{proof}

\begin{remark}\label{rem:1excessive}
	With respect to the linear writing convention as in Remark \ref{rem:linearconvention} we get, by the bijection $\mu\mapsto \beta := \frac{1}{\mu}-1$ from $(0,1)$ to $(0,+\infty)$,
		\[G_\mu ((1-\mu) w)=\tilde{G}_{\frac{1}{\mu}}\left(\frac{1-\mu}{\mu}w\right)=\tilde{G}_{1+\beta}(\beta w),\quad \mu\in (0,1).\]
	In case the resolvent operators are linear, we get the usual definition of $1$-excessiveness as in \cite[Definition III.1.1]{Sta}. 
\end{remark}

To formulate the next statement, we introduce a condition dual to \eqref{D1}:

\setlist[enumerate,1]{start=1}
\begin{enumerate}[label=(D\arabic*$^\ast$), ref=D\arabic*$^\ast$]
\item\label{D1star} The adjoint semigroup of the $C_0$-semigroup in \eqref{D1} leaves $\V$ invariant and its restriction to $\V$ is again a $C_0$-semigroup.
\end{enumerate}

For generalized forms $\E$ which are order preserving and satisfy \eqref{D1star}, we can provide a criterion for elements of $\F$ to be $\E_1$-excessive.

\begin{proposition}\label{le:Glambdapurepotential}
	Let $\E$ be a generalized form and $u\in \F$. 
	\begin{enumerate}
	\item[(i)] Suppose that $\E$ is order preserving. If the inequality
		\begin{align}\label{eq:euvgreater0}
		\E_1(u,v)\geq 0,\quad  v\in \V,\ v\geq 0,
	\end{align}
		holds, then $u$ is $\E_1$-excessive. 
		\item[(ii)] If \eqref{D1star} holds, then
		\[\E_1(u,v)=\lim_{\lambda \to 0}\E_1(G^1_{\lambda} u,v),\quad v\in \V.\]
		If, in addition, $u$ is $\E_1$-excessive, then \eqref{eq:euvgreater0} holds.
		\end{enumerate}
\end{proposition}

\begin{remark}
	For linear $M$ as in Remark \ref{rem:Mcoerclform} an analogous statement is given in \cite[Proposition III.1.3]{Sta}.
\end{remark}

Given $h\in \Hcal$, we write 
\[\M_h:=\{u\in \Hcal\ |\ u\geq h\text{ and }u\text{ is }\E_1\text{-excessive}\}\]
for the set of $\E_1$-excessive $u\in \Hcal$ dominating $h$. For order preserving forms an argument \cite{CaFEwRMR, Mok} based on the lattice properties of $\mathcal{H}$ gives the following.

\begin{lemma}\label{L:minimal}
Let $\E$ be an order preserving generalized form and $h\in \Hcal$. If $\M_h$ is nonempty, then it has a minimum $e_h\in \M_h$.
\end{lemma}

We call $e_h$ the \emph{$\E_1$-reduced function} of $h$.

\begin{proof}
Since $\E$ is order preserving, also $\E_1$ is order preserving. Then by Proposition \ref{leResOP} the operators $G_\lambda^1$ are order preserving, and the result follows using \cite[Theorem 1]{CaFEwRMR}.
\end{proof}

For suitable choices of $h$ one can guarantee that $\M_h$ is nonempty. In the proof of the following result Proposition \ref{le:Glambdapurepotential} is applied. Details are given in Section \ref{sec:proofs2} below.

\begin{theorem}\label{prop:hexc}
		Let $\E$ be an order preserving generalized form and let $\varphi$ be an element of $\Hcal$ which is strictly positive, $\varphi>0$. 
\begin{enumerate}		
	\item[(i)]	The function 
	\begin{align}\label{def:h}
		h:= G_1 \varphi
	\end{align}
	is $\E_1$-excessive and, as a consequence, $\M_h$ is nonempty.
	\item[(ii)] For any $\chi\in \Hcal$ with $0\leq \chi\leq 1$ the $\E_1$-reduced function $e_{h\chi}$ of $h\chi$ is well defined and $e_{h\chi}\leq h$. Moreover, $e_{h\chi}\in \V$.
	\end{enumerate}
\end{theorem}

Now suppose that $X$ is a Polish space, $\mathcal{X}=\fB(X)$ is the Borel $\sigma$-algebra and $m$ is a ($\sigma$-finite) Borel measure on $X$ with full support. Then $\fB(I\times X) =\fB(I)\otimes \fB(X)$, and also $\nu\times m$ has full support. The following is a consequence of Theorem \ref{prop:hexc}.

\begin{corollary} Let $\E$ be an order preserving generalized form and let $\varphi$ be an arbitrary element of $\Hcal$ which is strictly positive, $\varphi>0$. 
	\begin{enumerate}
		\item[(i)] For $h$ of the form \eqref{def:h} and any open set $U\subset I\times X$ the $\E_1$-reduced function $h_U:=e_{h\ind_U}$ is well defined.
		\item[(ii)] We have $h_U\leq h$ and $h=h_U$ $\nu\times m$-a.e. on $U$.
	\end{enumerate}
\end{corollary}
	
By (i) we can introduce the following capacity associated with $\E$.

	\begin{definition}\label{defCap}
		Let $\E$ be an order preserving generalized form, let $\varphi\in \Hcal$ be strictly positive, $\varphi>0$, and let $h$ be as in \eqref{def:h}. Given an open set $U\subset I\times X$, we define its \emph{capacity} by
		\begin{align*}
			\cpct_\varphi(U):= (h_U,\varphi)_\Hcal.
		\end{align*} 
		Given an arbitrary set $A\subset I\times X$, we define its capacity by
		\begin{align}\label{defcapgeneralset}
			\cpct_\varphi(A):= \inf_{A\subset U,\ U \text{open}} \cpct_\varphi(U).
		\end{align}
	\end{definition}

	\begin{remark}\mbox{}
		\begin{enumerate}
			\item[(i)] For linear $M$ as in Remark \ref{rem:Mcoerclform} Definition \ref{defCap} corresponds to \cite[Definition III.2.5]{Sta}.
			\item[(ii)] Using Theorem \ref{prop:hexc} (ii), we find that $\cpct_\varphi(U)= \E_1(h, h_U)$ for any open $U\subset I\times X$.
		\end{enumerate}
	\end{remark}	

	The subsequent properties of $\cpct_\varphi$ are standard and follow as in the linear setting (\cite[\S III.2]{Sta}, \cite[\S III.2]{DF}). For convenience we provide a proof in Section \ref{sec:proofs2}.
	\begin{lemma}\label{le:propCap} Let $\E$ be an order preserving generalized form, let $\varphi\in \Hcal$ be strictly positive, $\varphi>0$, and let $h$ be as in \eqref{def:h}.
		\begin{enumerate}
			\item[(i)]
			If $A, B$ are subsets of $I\times X$ such that $A \subset B$, then 
			\begin{align*}
				\cpct_\varphi(A)\leq \cpct_\varphi(B).
			\end{align*}
			\item[(ii)] If $(K_n)_{n\in \NN}$ is a decreasing sequence of compact subsets of $I\times X$, then
			\begin{align*}
				\cpct_\varphi\left(\bigcap_{n\in \NN}K_n\right)= \inf_{n\in \NN}\cpct_\varphi(K_n).
			\end{align*}
			\item[(iii)] If $(U_n)_{n\in \NN}$ is an increasing sequence of open subsets of $I\times X$, then
			\begin{align*}
				\cpct_\varphi (\bigcup_{n\in \NN}U_n)=\sup_{n\in \NN}\cpct_\varphi(U_n).
			\end{align*}
			\item[(iv)] Every Borel set $A\in \fB(I\times X)$ such that $\cpct_\varphi(A)=0$ is a $\nu \times m$-null set.
		\end{enumerate}
	\end{lemma}

\section{Examples}\label{S:Ex} 
We discuss some examples for the operators $M$ and $\Lambda$.

\subsection{The operator $M$}\label{sec:examplesM}
Let $H$ and $V$ be as in Section \ref{S:prelim} and let $p\geq  2$. Let $L: V\rightarrow V'$ be an operator such that 
$t\mapsto L(u(t)) \text{ is }V'$-measurable on $I$ for each $\nu$-version of $u\in \V$
(cf. \cite[2591]{LRDaS2018}). We discuss the following conditions on $L$:
\setlist[enumerate,1]{start=0}
\begin{enumerate}[label=(L\arabic*), ref=L\arabic*]
	\item\label{L0} $L(0)=0$,
	\item\label{L1} For all $u,v,w\in V$ the map $\tau\mapsto  {_{V'}}\langle L(u+\tau v), w\rangle{_V}$
	is continuous in $\tau \in \mathbb{R}$,
	\item\label{L2} For all $u,v\in V$, we have $ {_{V'}}\langle L u -L v,u-v\rangle{_V} \geq 0$.
	\item\label{L3} There is some $c>0$ such that 
		${}_{V'}\langle L u ,u\rangle_V \geq c\| u\|^p_V$ for all $u\in V$,
	\item\label{L4} There is some $c'>0$ such that  $\Vert L u \Vert_{V'} \leq c'\Vert u\Vert_V^{p-1}$ for all $u\in V$,
	\item\label{L5} For all $u,v\in V$ we have
	\[u^+ \in V\quad \text{and}\quad {}_{V'}\langle L(v -u^-)- L v, u + u^-\rangle_{V} \geq 0,\]
	\item\label{L6} For all $u,v\in V$ and $c\geq 0$ we have
		\[(u-c)^+\in V\quad \text{and}\quad {}_{V'}\langle L(v + u\wedge c)- L v, (u-c)^+\rangle_{V} \geq 0.\]
\end{enumerate}
Under condition \eqref{L4}, $L$ induces an operator $M:\V\rightarrow \V'$ given by $(M u)(t):= L(u(t))$, $t\in I$.

\begin{lemma}
	If $L:V\rightarrow V'$ satisfies \eqref{L0}, \eqref{L1}, \eqref{L2}, \eqref{L3} and \eqref{L4}, then $M:\V\rightarrow \V'$ satisfies \eqref{M0}, \eqref{M1}, \eqref{M2}, \eqref{M3} and \eqref{M4}. If in addition \eqref{L5} or \eqref{L6} is valid, then \eqref{M5} or \eqref{M6} holds, respectively.
\end{lemma}

We only show that \eqref{L3} implies \eqref{M3}. 
\begin{proof}
	 
	 	Let $\lambda>0$ and $C:=\min(\lambda c, 1)$. Then, by \eqref{L3},
\[{}_{V'}\langle (\lambda L+I) v ,v\rangle_V \geq C(\| v\|^p_V+\|v\|_H^2),\qquad v\in V,\]
and therefore
\[{}_{\V'}\langle M_\lambda u,u\rangle_{\V}\geq C \int_I \left(\| u(t) \|_V^p +\| u(t) \|_H^2\right)\d t=C \left(\| u \|_{L^p(I, V)}^p+ \|u\|_\Hcal^2\right)\]
for all $u\in \V$. Since $\|u\|_\V=\max\left(\| u \|_{L^p(I, V)},\|u\|_\Hcal\right)$, we have 
\[\| u \|_{L^p(I, V)}^p+\|u\|_\Hcal^2\geq \|u\|_\V^2\]
for all $u\in \V$ with $\|u\|_\V\geq 1$:
If $\| u \|_{L^p(I, V)}$ is maximal, then $\| u \|_{L^p(I, V)}^p=\| u \|_{L^p(I, V)}^2\| u \|_{L^p(I, V)}^{p-2}\geq \| u \|_\V^2$. If $\|u\|_\Hcal$ is maximal, then $\|u\|_\Hcal^2=\|u\|_\V^2$.
Therefore, for all $u\in\V$ with $\|u\|_\V\geq 1$,
\begin{align*}
	\frac{{}_{\V'}\langle M_\lambda u,u\rangle_{\V}}{\|u\|_\V}\geq C\|u\|_\V,
\end{align*}
which gives \eqref{M3}.
\end{proof}

\begin{example}\label{ex:pLaplace}
Let $(X,\fX, m)$ be a finite measure space and 
$(\A, D(\A))$ a local (symmetric) Dirichlet form on $H$ in the sense of \cite[Definition I.5.1.2]{BouHir} which admits a carr\'e du champ operator $\Gamma$ \cite[Prop. I.4.1.3]{BouHir}. We assume that $V_p:= \{u\in D(\A)\cap L^p(X,m): \Gamma(u)^{1/2}\in L^p(X,m)\}$ is dense in $H$. Then $V_p$, endowed with
  	$\|u\|_{V_p}:= \big(\int_X\vert u\vert^p\d m+\int_X\Gamma(u)^{p/2}\d m \big)^{1/p}$, $u\in V_p$,
  	is a reflexive Banach space, see \cite[Proposition 3.2]{BBR} or \cite{hinz2020}, and 
 $V_p\subset H\cong H'\subset V_p'$ is a Gelfand triple. Setting 
 	 \begin{align*}
	\A^p(u,v):= \int_X\Gamma(u)^\frac{p-2}{2}\Gamma(u,v)\d m,\quad u,v\in V_p,
\end{align*}
gives a well-defined form $(\A^p,V_p)$ such that	$| \A^p(u,v)|\leq \A^p(u)^{(p-1)/p}\|v\|_{V_p}$ for all $u,v\in V_p$ \cite[Proposition 3.3]{BBR}. The operator $L_p:V_p\rightarrow V_p'$ defined by $(L_p u)(v) := \A^p(u,v)$, $u,v\in V_p$, satisfies \eqref{L0}, \eqref{L1}, \eqref{L2}, \eqref{L4}, \eqref{L5} and \eqref{L6}, one can follow the arguments of \cite[Theorems 3.5 and 3.6]{BBR}. We point out that a proof of \eqref{L5} and \eqref{L6} can be given using \cite[Corollary I.7.1.2]{BouHir}, which avoids any assumptions of regularity. 

If there is some constant $k>0$ such that
\begin{align}\label{Acoercive}
		\|u\|_H^2\leq k\A(u),\quad u\in D(\A),
	\end{align}
then $L_p$ also satisfies \eqref{L3}, see the proof of \cite[Theorem 3.5]{BBR}. This is the case, for example,
if $X=\Omega \subset\RR^n$ is a bounded Lipschitz domain, $\fX=\fB(\Omega)$, $m$ the Lebesgue measure and $\A(u,v):=\int_\Omega \nabla u\nabla v \d m$, $u,v\in D(\A):= H^{1,2}_0(\Omega)$. Then $\Gamma(u,v)=\nabla u\nabla v$, $\A^p(u,v)=\int_\Omega |\nabla u|^{p-2} \nabla u\nabla v \d m$, $u,v\in V_p=H^{1,p}_0(\Omega)$, and $L_p$ is the $p$-Laplace operator $u\mapsto -\diverg(|\nabla u|^{p-2}\nabla u)$ in variational sense, \cite[515]{BBR}. 

An otherwise tractable example where \eqref{Acoercive} fails to hold is the Dirichlet form $\A(u,v)= \int_E (\overline{\nabla} u, \overline{\nabla} v)_K \d \mu$, $u,v\in D(\A)$ on $L^2(E,\mu)$ constructed in \cite[Corollary II.3.13]{DF}, where  $(E, K, \mu)$ is an abstract Wiener space  \cite[Section II.3 (c)]{DF}. The operator $\overline{\nabla}$ is the Malliavin gradient \cite[Remark II.3.14]{DF}. The density of $V_p$ in $H$ follows from the known density in $H$ of the space $\F C_b^\infty$ of cylindrical functions $u=f(l_1,\ldots, l_d)$, where $d\in \NN$, $f\in C_b^\infty(\RR^d)$, $l_1,\ldots, l_d\in E'$, \cite[p. 54]{DF}. Since the elements of $\F C_b^\infty$ are bounded and $\mu$ is finite, $\F C_b^\infty\subset L^p(E,\mu)$. To see that $\Gamma(u)^\frac{1}{2}\in L^p(E,\mu)$, take an orthonormal basis $\{e_j| j \in \NN\}$ of $K$. Then $\Gamma(u)=\sum_{j\in \NN} \vert \frac{\partial u}{\partial e_j}\vert^2$ for any $u=f(l_1,\ldots, l_d)$
by \cite[Remark II.3.7]{DF} and, using Parseval's identity and $\|l_i \|_K\leq \kappa \|l_i \|_{E'}$ with a constant $\kappa>0$, for all $i$,
	\begin{multline}
		\sum_{j\in \NN} \vert \frac{\partial u}{\partial e_j}\vert^2 \leq
		c_d \sum_{j\in \NN}\sum_{i=1}^{d} \vert \frac{\partial f}{\partial x_i}(l_1,\ldots, l_d)\vert^2 \vert {}_{E'}\langle l_i, e_j \rangle_E\vert^2\\
		\leq c_d \| f\|_{C^1(\mathbb{R^d})}^2 \sum_{i=1}^{d}\sum_{j\in \NN} \vert ( l_i, e_j )_K\vert^2\leq c_d \kappa^2\| f\|_{C^1(\mathbb{R^d})}^2\sum_{i=1}^{d} \|l_i \|_{E'}^2<\infty.\notag
	\end{multline}
For $(\A_1,D(\A))$ in place of $(\A,D(\A))$ the inequality \eqref{Acoercive} holds and one obtains an operator which satisfies \eqref{L0}--\eqref{L5}, but not \eqref{L6} if $p:2$. The modified operator $\widetilde{L}_p:V_p\to V_p'$ defined by
	\begin{align*}
		{}_{V_p'}\langle \widetilde{L}_p u,v\rangle_{V_p}:=\A^p(u,v)+\int_X |u|^{p-2}u\,v\d m,\quad u,v\in V_p,
	\end{align*}
	satisfies \eqref{L0}--\eqref{L6}.
\end{example}

\begin{example}
Let $X:=\Omega\subset \RR^n$ be a bounded domain, choose $\fX:=\fB(\Omega)$ and let $m$ be the Lebesgue measure. Given 
$0<s<1$, let $V:= H^{s,p}_0(\Omega)$ be the completion of $C_c^\infty(\Omega)$ with respect to $\|u\|_V := \big(\|u\|_{L^p(\Omega)}^p + [u]_{H^{s,p}(\RR^n)}^p\big)^{1/p}$, where $[u]_{H^{s,p}(\RR^n)} =\Big(\int \limits_{\RR^n }\int \limits_{\RR^n }\vert u(x)-u(y)\vert^p\frac{\d y\d x}{\vert x-y\vert^{n+sp}}\Big)^{1/p}$.

Clearly $(V, \|\cdot\|_V)$ is a reflexive Banach space \cite[422]{brasco2014fractional}, and the spaces $V= H^{s,p}_0(\Omega)$, $H=L^2(\Omega)$ and  $V'=H^{-s,p'}(\Omega)$ form a Gelfand triple. The fractional $p$-Laplace operator $(-\Delta_p)^s:V\to V'$ can be defined by 
\begin{align}\label{fracpLaplace}
	{}_{V'}\langle (-\Delta_p)^s u, v \rangle_V := \int \limits_{\RR^n} \int \limits_{\RR^n}\frac{\vert \delta_{x,y}u\vert^{p-2}\delta_{x,y}u\ \delta_{x,y}v}{\vert x-y\vert^{n+sp}}\d y\d x,\quad u,v\in V,
\end{align}
here we use the notation $\delta_{x,y}u:= u(x)-u(y)$, cf. \cite[7]{brasco2016second}. Using Hölder's inequality one can show that $\|(-\Delta_p)^s u \|_{V'}\leq \|u\|_V^{p-1}$ for all $u\in V$, which gives \eqref{L4}. Condition \eqref{L0} is obvious, \eqref{L1} and \eqref{L2} follow as in the local case, \eqref{L3} can be shown using the fractional Poincar\'e inequality \cite[Lemma 2.4]{brasco2014fractional}. We briefly address \eqref{L5}, \eqref{L6} follows analogously. The known behaviour of $H^{s,p}_0(\Omega)$ under Lipschitz compositions gives $u^+\in V$ for all
$u\in V$. Now 
{\footnotesize
\begin{align*}
	&{}_{V'}\langle (-\Delta_p)^s(v-u^-)- (-\Delta_p)^s(v), u+u^-\rangle_V=\\
	&\int \limits_{\{u\leq 0\}}\int \limits_{\{u> 0\}} (\vert \delta_{x,y} v -u^-(x)\vert^{p-2} (\delta_{x,y} v-u^-(x)) - \vert \delta_{x,y} v \vert^{p-2} \delta_{x,y} v) (-u^+(y))\frac{\d y\d x}{\vert x-y\vert^{n+sp}} \\
	+&\int \limits_{\{u> 0\}}\int \limits_{\{u\leq 0\}}( \vert \delta_{x,y} v + u^-(y)\vert^{p-2} (\delta_{x,y} v+u^-(y)) - \vert \delta_{x,y} v \vert^{p-2} \delta_{x,y} v) u^+(x) \frac{\d y\d x}{\vert x-y\vert^{n+sp}}.
\end{align*}
}
Fubini's Theorem and swapping variables show that this equals twice
{\footnotesize
\begin{align*}
-\int \limits_{\{u\leq 0\}}\int \limits_{\{u> 0\}}(\vert\delta_{x,y}v-(-u(x))\vert^{p-2}(\delta_{x,y}v-(-u(x))) -\vert \delta_{x,y}v\vert^{p-2}\delta_{x,y}v) u(y) \frac{\d y\d x}{\vert x-y\vert^{n+sp}},
\end{align*}
}
which is nonnegative because $\vert a-b\vert^{p-2}(a-b)\leq \vert a\vert^{p-2}a$ for all $a\in \RR, b\geq 0$.
\end{example}

\subsection{The linear perturbation $\Lambda$}
We give examples for the linear perturbation operator $(\Lambda, D(\Lambda, \Hcal))$.

\begin{example}
Let $H$ and $V$ be as in Section \ref{S:prelim}.
Consider the time derivative $-\frac{d}{ d t}$ in distributional sense on the domain $D\left(-\frac{d}{dt},\Hcal\right)$ consisting of all $u\in \Hcal$ such that $ -\frac{d}{dt}u\in \Hcal$ and $u(0)=0$. Note that this initial condition is well-defined after a suitable redefinition of $u$. See \cite[Example I.4.9 (iii)]{Sta} or \cite[\S 3.4.3]{LMa}. The operator $\left(-\frac{d}{d t}, D\left(-\frac{d}{d t},\Hcal\right)\right)$ generates the strongly continuous contraction semigroup of right translations over $\Hcal$ given by $U_t:\Hcal\rightarrow \Hcal,\ U_t u(s):=
\ind_I(s-t)	u(s-t)$, $s\in I$,  $t>0$; here $\ind_I$ denotes the indicator of $I$, and $u$ is silently extended by zero beyond $I$. It is easily seen that $\left(-\frac{d}{d t}, D\left(-\frac{d}{d t},\Hcal\right)\right)$ fulfills condition \eqref{D1} and, since $(U_t)_{t>0}$ is obviously sub-Markovian, is a Dirichlet operator \cite[Proposition I.4.3]{DF}. The domain $\F$ consists of all $u\in \V$ such that $\frac{d}{dt} u\in \V'$ and $u(0)=0$ \cite[Remark I.2.10]{Sta}. Using integration by parts, it is quickly seen that the adjoint semigroup of left translations satisfies \eqref{D1star}.
\end{example}

\begin{example}
Let $I=[0,\infty)$ and let $k:(0,\infty)\to [0,\infty)$ be locally integrable on $I$, non-increasing, right continuous and such that $\lim_{s\to \infty} k(s)=0$. Then there is a $\sigma$-finite measure $M^k$ on $((0,\infty), \fB((0,\infty)))$ such that $M^k((s, \infty))=k(s)$ for all $s\in (0, \infty)$ \cite[12]{LRDaS2021}. Let $\CC_{\geq 0}:= \{z\in \CC| \text{Re } z \geq 0\}$ and $\CC_{>0}:= \{z\in \CC| \text{Re } z > 0\}$. The function $\psi^k: \CC_{\geq 0}\rightarrow \CC, \psi^k(\lambda):= \int_{(0,\infty)}(1- e^{-\lambda\tau})M^k(\d \tau)$, is well defined \cite[13]{LRDaS2021}, holomorphic on $\CC_{>0}$ and continuous on $\CC_{\geq 0}$ \cite[25]{SchillingSongVondracek2012}, and for fixed $t\in I$ the same is true for 
$\lambda\mapsto e^{-t\psi^k(\lambda)}$ \cite[13]{LRDaS2021}. The restriction of $t\psi^k$ to $(0,\infty)$ is a nonnegative Bernstein function \cite[13]{LRDaS2021} and, as a consequence, there exists a unique probability measure $\mu^k_t$ on $(I, \fB(I))$ such that
$e^{-t\psi^k(\lambda)}=\int_{I}e^{-\lambda s}\mu_t^k(\d s)$, $\lambda >0$,
\cite[Theorem 3.7, 1.4]{SchillingSongVondracek2012}. For $t>0$ and $f\in \Hcal$ set 
$U_t^k f:=  \int_{0}^{\infty}U_s f \mu_t^k(\d s)$, where the operators $U_s$, $s>0$, are as in the preceding example and $U_0$ is the identity. It is well known that $(U_t^k)_{t>0}$ is a strongly continuous contraction semigroup on $\Hcal$ \cite[\S II.4 b]{DF}. It leaves $\V$ invariant and it can be restricted to a strongly continuous semigroup on $\V$ which is contractive \cite[8]{LRDaS2021}. Therefore the infinitesimal generator $(\Lambda^k, D(\Lambda^k, \Hcal))$ of $(U_t^k)_{t>0}$ satisfies \eqref{D1}. Since $(U_t)_{t>0}$ is sub-Markovian, so is $(U_t^k)_{t>0}$, and $\Lambda^k$ is a Dirichlet operator. The closure $(\Lambda^k, \F^k)$ of  $\Lambda^k: D(\Lambda^k, \Hcal)\cap \V\rightarrow \V'$ is minus the time-fractional derivative operator 
\begin{equation}
	\Lambda^k u=-\frac{d}{d t}\int_{0}^{t}k(t-s)u(s)\d s,\quad t\in I,\quad u\in \F^k,
\end{equation}
where $\frac{d}{d t}$ is to be understood in the distributional sense \cite[Theorem 2.1]{LRDaS2021}. In the special case $k(t):= \frac{t^{-\beta}}{\Gamma(1-\beta)}$, $t>0$ with $0<\beta<1$, $-\Lambda^k u$ recovers the Caputo time-fractional derivative of order $\beta$ of a function $u\in \F^k$ zero at zero, cf. \cite{LRDaS2018}. Integration by parts can be used to identify the adjoint semigroup, which satisfies \eqref{D1star}.

\end{example}

\section{Proofs and complements}\label{S:Proofs}

Recall \eqref{M3star}, which as a single condition is stronger than \eqref{M3}, cf. \eqref{E:M3star}. This is different if also \eqref{M2} holds.

\begin{lemma}\label{L:M3equivalence} Let $(M,\V)$ be as in \eqref{E:Mmap} and suppose that it satisfies \eqref{M2}. Then \eqref{M3} and \eqref{M3star} are equivalent.
\end{lemma}

\begin{proof} It suffices to show that \eqref{M3} implies \eqref{M3star}
Let $u_0$ and $\lambda$ be as in  \eqref{M3star}. The monotonicity \eqref{M2} of $M_\lambda$, together with Cauchy-Schwarz, gives 
\begin{align*}
{}_{\V'}\langle M_\lambda u,u-2u_0\rangle_\V
&\geq{}_{\V'}\langle M_\lambda(2u_0),u-2u_0\rangle_\V\\
&\geq-\|M_\lambda(2u_0)\|_{\V'}\big(\|u\|_\V+2\|u_0\|_\V\big)
\end{align*}
for any $u\in \V$. Using
\begin{equation}\label{E:naivedecomp}
u-u_0=\frac12 u+\frac12 (u-2u_0), 
\end{equation}
we obtain 
\[\frac{{}_{\V'}\langle M_\lambda u,u-u_0\rangle_\V}{\|u\|_{\V}}
\geq \frac{
{}_{\V'}\langle M_\lambda u,u\rangle_\V}{2\|u\|_{\V}}
-\|M_\lambda(2u_0)\|_{\V'}\Big(\frac12+\frac{\|u_0\|_\V}{\|u\|_\V}\Big)\]
whenever $u\neq 0$. Letting $\|u\|_{\V}\to \infty$, the first summand goes to infinity by \eqref{M3}, while the second remains bounded.

\end{proof}

\subsection{Preservation of order and sub-Markovianity}\label{sec:proofs}

We first establish one implication in Proposition \ref{leResOP} by adapting arguments from the proof of \cite[Proposition I.4.4]{Sta} to the setting of generalized order preserving forms.

\begin{proof}[Proof of Proposition \ref{leResOP}, one direction]
	Let $u,v\in \F$. By \eqref{ineq:ordpres} we have $(u-v)^-\in \V$ and
	\begin{align}\label{inequEminus}
		&{}_{\V'}\langle E u - E v, \left(u-v\right)^-\rangle_{\V}=-{}_{\V'}\langle E v - E u, \left(v-u\right)^+\rangle_{\V}\leq 0.
	\end{align}
Let $f,g\in \Hcal$ be such that $f\geq g$. Given $\lambda >0$, set $u:= G_\lambda f\in \F$ and $v:= G_\lambda g\in \F$. Using  \eqref{inequEminus}, we find that
	\begin{align*}
		0&\geq \lambda\:  {}_{\V'}\left\langle E u - E v, (u-v)^-\right\rangle_{\V} \\
		&={}_{\V'}\langle E_\lambda u,(u-v)^-\rangle_\V-{}_{\V'}\langle E_\lambda v,(u-v)^-\rangle_\V-(u-v,(u-v)^-)_\Hcal\\
		&=\left(f- g, (u-v)^-\right)_\Hcal -\left(u-v,(u-v)^-\right)_\Hcal \\
		&\geq \| (u-v)^-\|^2_\Hcal.
	\end{align*}
	This shows that $(u-v)^-=0$, which implies $u\geq v$.
\end{proof}

Recall that a \emph{normal contraction} is a map $T:\RR\rightarrow\RR$ such that $T0=0$ and $\vert T x -T y\vert\leq \vert x-y\vert$
for all $x,y\in \RR$. One says that a normal contraction $T$ \emph{$C$-operates} on an operator $M:\V\rightarrow \V'$ if 
\begin{align}\label{defCop}
	Tu \in \V\quad \text{and}\quad {}_{\V'}\langle M(v +Tu)- M v, u -Tu\rangle_{\V} \geq 0
\end{align}
holds for all $u,v\in \V$ \cite[20-21]{Beu}, \cite[474, 482]{CalMon}.
\begin{remark}
	The conditions \eqref{M5} and \eqref{M6} above correspond to \eqref{defCop} with the normal contraction $T_c x= x\wedge c$ for $c=0$ and for all $c\geq0$, respectively.
\end{remark}
The following result will be used in the proofs of Theorem \ref{thm:OP} and Theorem \ref{thm:DF} below. 

\begin{lemma}\label{le:inequTCop}
Let $M:\V\rightarrow \V'$ be as in \eqref{E:Mmap} and let $T:\RR\rightarrow \RR$ be a normal contraction which $C$-operates on $M$.
	\begin{enumerate}
		\item[(i)] We have
		\begin{equation}\label{inequuminusTu}
			{}_{\V'}\langle M u , u-T u\rangle_{\V}\geq {}_{\V'}\langle M (u-T u) , u-T u\rangle_{\V},\quad u\in \V.
		\end{equation}
		\item[(ii)] If, moreover, \eqref{M3} and \eqref{M4} hold, then for each $u\in \F$ there is a sequence $(u_n)_{n\in \NN}\subset D(\Lambda,\V)$ such that
		\begin{equation*}
			\lim_{n\to\infty }u_n =u \text{ strongly in $\F$ \ and}\quad  \lim_{n\to\infty} (u_n - T u_n)= u - T u \text{ weakly in $\V$.}
		\end{equation*}
	\end{enumerate}
\end{lemma}
Statement (ii) is a generalization of the key step in the proofs of \cite[Lemma I.4.5]{Sta} and \cite[Lemma I.4.7]{Sta}.

\begin{proof} Item (i) is immediate from \eqref{defCop} with $v=u-T u$. We prove (ii). Given $u\in \F$, let $(u_n)_{n\geq 1}\subset D(\Lambda, \V)$ be such that $\lim_{n\to \infty}u_n=u$ strongly in $\F$. Then also $\lim_{n\to \infty}(u_n-T u_n)= u-T u$ strongly in $\Hcal$. By (i) we have 
		\begin{align*}
			&{}_{\V'}\langle M_1 (u_n-T u_n), u_n-T u_n \rangle_\V \leq \|M u_n\|_{\V'}\| u_n-T u_n\|_\V+ \| u_n- T u_n\|_\Hcal^2
		\end{align*}
		for all $n\in \NN$. The strong convergence in $\F$ gives $\sup_{n \in \NN}\|u_n\|_\V<+\infty$ and \eqref{M4} then implies $S_1:=\sup_{n\in \NN} \|M u_n\|_{\V'}<+\infty$. The strong convergence in $\mathcal{H}$ gives $S_2:=\sup_{n\in \NN}\| u_n- T u_n\|_\Hcal^2<\infty$. If $J\subset \NN$ denotes the set of indices $n$ such that 
\begin{equation}\label{E:naive}		
		\|u_n-T u_n\|_\V\geq 1,
		\end{equation} 
		then 
		\begin{align*}
			\frac{{}_{\V'}\langle M_1 (u_n-T u_n),u_n- T u_n\rangle_\V}{\| u_n-T u_n\|_\V} \leq S_1+S_2,\quad n\in J. 
		\end{align*}
	  Using  \eqref{M3} together with \eqref{E:naive}, we obtain $\sup_{n\in \NN}\|u_n-T u_n\|_\V<\infty$. Since $\V$ is reflexive, there is a sequence $(n_k)_{\in\mathbb{N}}$ such that $\lim_{k\to\infty} n_k=\infty$ and $(u_{n_k} - T u_{n_k})_{k\in\mathbb{N}}$ converges weakly in $\V$ to some $w\in \V$ as $k\to\infty$. By the convergence in $\Hcal$ and Mazur's lemma it follows that $w=u - T u$.
\end{proof}

The proof of Theorem \ref{thm:OP} uses the following statement. 
	\begin{lemma}\label{leMTmonotone}
	For any operator $M:\V\rightarrow \V'$ as in \eqref{E:Mmap} that satisfies \eqref{M2} and \eqref{M5} we have
	\begin{align}\label{inequNlpospresform}
		{}_{\V'}\langle M u - M v, (u-v )^+\rangle_{\V}\geq 0,\quad u,v\in \V.
	\end{align}
\end{lemma}

\begin{remark}\mbox{}
	\begin{enumerate}
		\item[(i)] An Operator that satisfies \eqref{inequNlpospresform} is called $T$-monotone \cite[160]{BreStamp}.
		\item[(ii)] In \cite[Proposition 1.2]{CalMon} an analogous result is shown under the assumption that the modulus $|\cdot|$ operates with respect to a monotone operator.
	\end{enumerate}
\end{remark}
 
 The crucial step in the proof is the application of \eqref{M5}, cf. the proof of \cite[Lemma 2.3.3]{Beu}. 

\begin{proof} For any $u,v\in \V$ conditions \eqref{M2} and \eqref{M5} give
	\begin{align*}
		&{}_{\V'}\langle M u, (u-v)^+\rangle_\V={}_{\V'}\langle M u, u-v+(u-v)^-\rangle_\V \\
		&\geq {}_{\V'}\langle M \left(v-(u-v)^-\right), u-v+(u-v)^-\rangle_\V \\
		&\geq {}_{\V'}\langle M v, u-v+(u-v)^-\rangle_\V={}_{\V'}\langle M v, (u-v)^+ \rangle_\V.&
	\end{align*}
\end{proof}

We establish Theorem \ref{thm:OP} following the proof of \cite[Lemma I.4.5]{Sta}.

\begin{proof}[Proof of Theorem \ref{thm:OP}]
	Let $u\in \F$ be arbitrarily chosen. Since \eqref{M5} is valid by Lemma \ref{le:inequTCop} there exists a sequence $(u_n)_{n\in \NN}$ in $D(\Lambda, \V)$ such that $\lim_{n\to \infty} u_n = u$ strongly in $\F$ and $\lim_{n\to \infty} u_n^+ = u^+$ weakly in $\V$.
	Using \eqref{inequlambdapospres2} we conclude:
	\begin{align*}
		{}_{\V'}\langle \Lambda u, u^+ \rangle_\V = \lim_{n\to\infty} {}_{\V'}\langle \Lambda u_n, u^+_n \rangle_\V=\lim_{n\to \infty} (\Lambda u_n, u^+_n)_\Hcal \leq 0.
	\end{align*}
	Together with \eqref{M5} and Lemma \ref{leMTmonotone} follows that $\E$ is order preserving.
\end{proof}

For convenience, we give a short proof of Lemma \ref{L:standard}.
\begin{proof}[Proof of Lemma \ref{L:standard}]
Suppose that $R$ is sub-Markovian and let $f,g\in \Hcal$ be such that $f\leq g$. For each $n\in \mathbb{N}$, set $g_n:=f+(g-f)\wedge n$. Then $g_n\in\Hcal$ and $0\leq g_n-f\leq n$. By the sub-Markov property we have $0\leq R g_n-R f\leq n$. Since $0\leq g-g_n\leq g-f$ and $\lim_{n\to\infty} g_n=g$ in $\Hcal$, the continuity of $R$ on $\Hcal$ gives $\lim_{n\to\infty} R g_n=R g$ in $\Hcal$ and, together with the preceding, $0\leq R g-R f$. To see \eqref{E:inftycontract}, suppose that $f,g\in \Hcal$ are such that $\|f-g\|_{L^\infty(I\times X,\fB(I)\otimes\fX, \nu\times m)}<\infty$. Clearly 
\[f\vee g-f\leq \|f-g\|_{L^\infty(I\times X,\fB(I)\otimes\fX, \nu\times m)},\] 
which by order preservation and the sub-Markov property gives
\[R g-R f\leq R(f\vee g)-R f\leq \|f-g\|_{L^\infty(I\times X,\fB(I)\otimes\fX, \nu\times m)}.\]
Since the same is true with the roles of $f$ and $g$ swapped, the right-hand side dominates $|R g-R f|$, and taking the $(\nu\times m)$-essential supremum, we arrive at \eqref{E:inftycontract}.

Conversely, suppose that $R$ is order preserving and contractive with respect to the $L^\infty$-norm. Let $f,g\in\Hcal$ and
		$c\geq 0$ be such that $0\leq f-g\leq c$. The first property gives $0\leq R f-R g$, the second gives
		gives $R f-R g\leq\|f-g\|_{L^\infty}\leq c$.
\end{proof}

\begin{remark}\label{R:relatedobs} A related observation is that if $R:\Hcal\to\Hcal$ is sub-Markov and $f,g\in \Hcal$ and $c\geq 0$ are such that $f-g\leq c$, then 
$0\leq f\vee g-g\leq c$ and, by the sub-Markov property and Lemma \ref{L:standard}, 
\[Rf-Rg\leq R(f\vee g)-Rg\leq c.\]
\end{remark}

We prove one direction in Proposition \ref{leRessubMarkov} using similar arguments as in \cite[Proposition I.4.6]{Sta}.

\begin{proof}[Proof of Proposition \ref{leRessubMarkov}, one direction.] Assume that $\E$ is a generalized Dirichlet form. Let $\lambda>0$, $u:= G_\lambda f, v:= G_\lambda g\in \F$ with $f,g\in \Hcal$ and $c\geq 0$ such that  $0\leq f-g\leq c$. By \eqref{D2}, we obtain
		\begin{align*}
			0&\geq  -\lambda {}_{\V'}\langle E u-E v, (u-v-c)^+\rangle_{\V}\\
			&= - {}_{\V'}\langle E_\lambda u -E_\lambda v, (u-v-c)^+ \rangle_\V + ( u -v , (u-v-c)^+)_\Hcal\\
			&= ( u -v -(f-g), (u-v-c)^+)_\Hcal \\
			&\geq ( u -v - c, (u-v-c)^+)_\Hcal\\
			&= \| (u-v-c)^+ \|^2_\Hcal.
		\end{align*}
		Thus, $(u-v-c)^+ =0$, which implies $u-v \leq c$. On the other hand, by \eqref{D2} for $c=0$, $\E$ is order preserving. The part of Proposition \ref{leResOP} we already established yields $u\geq v$, which gives \eqref{eq:SMres}.
		\end{proof}

For the remaining directions in Propositions \ref{leRessubMarkov} and \ref{leResOP} we use a different strategy.

		\begin{remark}\label{R:Wlambdacont}
We will use the fact that seen as operators $W_\lambda:\V'\to\Hcal$, the resolvent operators $W_\lambda$, $\lambda>0$, in \eqref{E:resW} are continuous: Given $(f_n)_{n\in \mathbb{N}}\subset \V'$ and $f\in \V'$ such that $\lim_{n\to\infty} f_n=f$ in $\V'$, the sequence $(u_n)_{n\in\mathbb{N}}$ of functions $u_n:=W_\lambda f_n$ is bounded in $\V$ by \eqref{M3}, note that, since ${}_{\V'}\langle \Lambda u_n,u_n\rangle_{\V}\leq 0$, we have ${}_{\V'}\langle M_\lambda u_n,u_n\rangle_{\V}\leq \|f_n\|_{\V'}\|u_n\|_{\V}$. Writing $u:=W_\lambda f$, we can use \eqref{E:resest} to see that 
\[\|u_n-u\|_\Hcal^2\leq {}_{\V'}\langle f_n-f,u_n-u\rangle_{\V}\leq \|f_n-f\|_{\V'}\big(\|u\|_{\V}+\sup_{n\in \mathbb{N}}\|u_n\|_{\V}\big),\]
which for $n\to \infty$ converges to zero.
\end{remark}

\begin{proof}[Proof of Propositions \ref{leRessubMarkov} and \ref{leResOP}, remaining directions.]

Assume first that the resolvent operators $G_\lambda$, $\lambda>0$, are sub-Markovian and let 
$u,v\in\F$ and $c\geq 0$. We set
	\[w:=v+(u-v)\wedge c\qquad \text{and}\qquad
	w_\lambda:=W_\lambda(w+\lambda Ev),\quad\lambda>0.\]
	Then $w-v\leq c$ and $u-w=(u-v-c)^+$. Applying $E_\lambda$ to the definition of $w_\lambda$ and rearranging, we obtain
	\begin{align}\label{equ:2}
		w-w_\lambda=\lambda(Ew_\lambda-Ev),
	\end{align}
	a priori as an identity in $\V'$. However, since the left-hand side is in $\Hcal$, also the right-hand side must be. 
	
	We claim that for all $\lambda>0$ we have
	\begin{align}\label{equ:3}
		w_\lambda-v\leq c.
	\end{align}
	To see this, let $(h_n)_{n\in\mathbb{N}}\subset\Hcal$ be such that  $\lim_{n\to\infty}h_n=Ev$ in $\V'$. Remark
	\ref{R:relatedobs} gives 
	\[W_\lambda(w+\lambda h_n)-W_\lambda(v+\lambda h_n)=G_\lambda(w+\lambda h_n)-G_\lambda(v+\lambda h_n)\leq c,\quad n\in\mathbb{N},\]
	and Remark \ref{R:Wlambdacont} gives \eqref{equ:3}.

	We next claim that 
	\begin{align}\label{equ:4}
		{}_{\V'}\langle Eu-Ev,u-w_\lambda\rangle_\V
		\geq{}_{\V'}\langle Ew_\lambda-Ev,u-w_\lambda\rangle_\V
		\geq\frac{1}{\lambda}\|w-w_\lambda\|_\Hcal^2
	\end{align}
	for all $\lambda>0$. The first inequality is exactly the monotonicity of $E$, which follows from \eqref{M2} and \eqref{inequ:Lambdauu}. To see the second, note that on $\{u-v>c\}$ we have
	$w=v+c\geq w_\lambda$ by \eqref{equ:3} and therefore
	$(w-w_\lambda,u-w)_\Hcal\geq 0$. Together with \eqref{equ:2} it follows that
			\begin{align*}
				{}_{\V'}\langle Ew_\lambda-Ev,u-w_\lambda\rangle_\V
				&=\frac{1}{\lambda}(w-w_\lambda,(u-w)+(w-w_\lambda))_\Hcal\\
				&\geq\frac{1}{\lambda}\|w-w_\lambda\|_\Hcal^2\notag.
			\end{align*}
			
	Our next goal is to show that 
\begin{equation}\label{E:supwlambda}	
	\sup_{\lambda>0}\|w_\lambda\|_{\V}<\infty, 
\end{equation}	
and our main tool will be \eqref{M3star}. The monotonicity of $E$ gives
			$(w-w_\lambda,w_\lambda-v)_\Hcal\geq 0$, and using Cauchy-Schwarz, we find that 
			\begin{align*}
				\|w_\lambda -v\|_\Hcal^2 &\leq (w-w_\lambda,w_\lambda-v)_\Hcal+ \|w_\lambda -v\|_\Hcal^2\\
				&=(w-v, w_\lambda -v)_\Hcal \\
				&\leq \| w-v\|_\Hcal \|w_\lambda -v\|_\Hcal,
			\end{align*}
			which gives $\|w_\lambda-v\|_\Hcal\leq\|w-v\|_\Hcal$ and, in particular, $\|w_\lambda\|_\Hcal\leq \|v\|_\Hcal+\|w-v\|_\Hcal$. Since 
			${}_{\V'}\langle Ew_\lambda-Ev,w_\lambda-u\rangle_\V\leq 0$ by the second inequality in \eqref{equ:4} and 
			${}_{\V'}\langle\Lambda(w_\lambda-u),w_\lambda-u\rangle_\V\leq 0$ by \eqref{inequ:Lambdauu}, we obtain
			\begin{align*}
				{}_{\V'}\langle M_1w_\lambda,w_\lambda-u\rangle_\V
				&={}_{\V'}\langle Ew_\lambda,w_\lambda-u\rangle_\V
				+{}_{\V'}\langle\Lambda w_\lambda,w_\lambda-u\rangle_\V
				+(w_\lambda,w_\lambda-u)_\Hcal\\
				&\leq{}_{\V'}\langle Ev+\Lambda u,w_\lambda-u\rangle_\V
				+(w_\lambda,w_\lambda-u)_\Hcal\\
				&\leq C(\|Ev+\Lambda u\|_{\V'}+ \|v\|_\Hcal +\|w -v\|_\Hcal)(\|w_\lambda\|_\V + \|u\|_{\V})
			\end{align*}
			where $C\geq 1$ is the maximum of $1$ and the norm of the embedding of $\Hcal$ in $\V'$. Assuming that $\|w_\lambda\|_\V \neq 0$, we obtain 
			\begin{align*}
				\frac{{}_{\V'}\langle M_1w_\lambda,w_\lambda-u\rangle_\V}{\|w_\lambda\|_\V + \|u\|_{\V}}&=\left(1-\frac{\| u \|_\V}{\|w_\lambda\|_\V+\| u\|_\V}\right) \frac{{}_{\V'}\langle M_1w_\lambda,w_\lambda-u\rangle_\V}{\|w_\lambda\|_\V}\\
				&\leq C(\|Ev+\Lambda u\|_{\V'}+ \|v\|_\Hcal +\|w -v\|_\Hcal).
			\end{align*}
			The existence of a sequence $(\lambda_n)_{n\in \NN}$ along which $\lim_{n\to\infty}\|w_{\lambda_n}\|_\V= \infty$ would contradict \eqref{M3star} for $M_1$. So \eqref{E:supwlambda} must hold.
	
	Now \eqref{equ:4} gives
	\begin{align}
	\frac{1}{\lambda}\|w-w_\lambda\|_\Hcal^2&\leq \|Eu-Ev\|_{\V'}\|u-w_\lambda\|_{\V}\notag\\
	&\leq \big(\|Mu\|_{\V'}+\|Mv\|_{\V'}+\|u\|_{\F}+\|v\|_{\F}\big)\big(\|u\|_{\V}+\sup_{\lambda>0}\|w_\lambda\|_{\V}\big) \notag
	\end{align}
	for all $\lambda>0$. Since by \eqref{M4} and \eqref{E:supwlambda} the right-hand side is finite, this implies that $\lim_{\lambda\to 0} w_\lambda=w$ in $\Hcal$. This fact, used together with \eqref{E:supwlambda} and the reflexivity of $\V$ as in the proof of Lemma \ref{le:inequTCop}, shows that $\lim_{n\to\infty}w_{\lambda_n}=w$ weakly in $\V$ along some sequence $(\lambda_n)_{n\in\mathbb{N}}$ with $\lim_{n\to\infty}\lambda_n=0$. In particular, $w\in \V$, so that also $(u-v-c)^+=u-w\in\V$. Now \eqref{D2} follows by taking $\lambda\to 0$ in \eqref{equ:4},
\[{}_{\V'}\langle Eu-Ev,(u-v-c)^+\rangle_\V=\lim_{n\to \infty}{}_{\V'}\langle Eu-Ev,u-w_{\lambda_n}\rangle_\V\geq 0.\]

If the resolvent operators $G_\lambda$, $\lambda>0$, are only order preserving, the same proof with $c=0$ shows that $\E$ is order preserving. The order preserving property of the operators $G_\lambda$  enters only for \eqref{equ:3} with $c=0$, and it is sufficient to prove this claim.
\end{proof}

The following is parallel to Lemma \ref{leMTmonotone}.
\begin{lemma}\label{leMDF}
	For any operator $M:\V\rightarrow \V'$ satisfying \eqref{M2} and \eqref{M6} we have for all $u,v\in \V$ and $c\geq 0$
	\begin{align}\label{inequNLDF}
		&{}_{\V'}\langle M u- Mv, (u-v-c)^+\rangle_\V\geq 0.
	\end{align}
\end{lemma}

\begin{proof}
	Let $u,v\in \V$ and $c\geq 0$. The conditions \eqref{M2} and \eqref{M6} give
	\begin{align*}
		&{}_{\V'}\langle M u ,(u-v-c)^+\rangle_\V\\
		&\geq {}_{\V'}\langle M(v+ (u-v)\wedge c ),(u-v-c)^+\rangle_\V \\ 
		&\geq {}_{\V'}\langle M v,(u-v-c)^+ \rangle_\V.
	\end{align*}
\end{proof}

Finally, we prove Theorem \ref{thm:DF}, cf. \cite[Proposition I.4.7]{Sta}.
\begin{proof}[Proof of Theorem \ref{thm:DF}]
	Let $w\in D(\Lambda, \Hcal)$ and $c> 0$.
	Since $(\Lambda, D(\Lambda, \Hcal))$ is a Dirichlet operator, we get 
	\begin{align*}
		&(\Lambda w, (w-c)^+)_\Hcal=c^2\Big(\Lambda \big(\frac{w}{c}\big), \big(\frac{w}{c}-1\big)^+\Big)_\Hcal \leq 0.
	\end{align*}
	The case $c=0$ follows from Remark \ref{rem:DOisPP}.
	Now let $u,v\in \F$ and $c\geq 0$. By Lemma \ref{le:inequTCop} there is a sequence $(w_n)_{n\in \NN}$ in $D(\Lambda,\V)$ such that $\lim_{n\to \infty} w_n = u-v$ strongly in $\F$ and $\lim_{n\to \infty} (w_n-w_n\wedge c) = u-v- (u-v)\wedge c$ weakly in $\V$. Combining this with the above, we arrive at
	\begin{flalign*}
		&-{}_{\V'}\langle \Lambda u-\Lambda v, (u-v-c)^+\rangle_{\V}=-\lim_{n\to \infty}(\Lambda w_n, (w_n-c)^+)_\Hcal\geq 0.
	\end{flalign*}
	Taking into account \eqref{M6} and Lemma \ref{leMDF}, we obtain \eqref{D2}.
\end{proof}

\subsection{Excessive functions and capacities}\label{sec:proofs2}

The following result will be used in the proof of Proposition \ref{le:Glambdapurepotential}
\begin{lemma}\label{L:supest}
Let $\E$ be a generalized form and assume \eqref{D1star}. Then there is some $\lambda_0>0$ such that 
\[\sup_{0<\lambda<\lambda_0}\|E_1G_\lambda^1u\|_{\V'}<\infty,\qquad u\in \F.\]
\end{lemma}

\begin{remark}\label{R:supGlambdaone}
For any $u\in \mathcal{F}$, we have $\sup_{\lambda>0}\|G_\lambda^1 u\|_{\V}<\infty$. This can for instance be seen using Lemma \ref{L:M3equivalence} and the proof of \cite[Lemma 3.3]{JT}. 
\end{remark}

\begin{proof}[Proof of Lemma \ref{L:supest}]
For each $\lambda>0$, let $R_\lambda:=(I-\lambda\Lambda)^{-1}$ denote the $\lambda$-resolvent operator associated with $(\Lambda, D(\Lambda,\V))$. Since by \eqref{D1star} the adjoint semigroup is $C_0$ on $\V$, there is some $\lambda_0$ such that $\sup_{0<\lambda<\lambda_0}\|R_\lambda^\ast\|_{\V\to\V}<\infty$. By duality, 
\begin{equation}\label{E:duality}
\sup_{0<\lambda<\lambda_0}\|R_\lambda\|_{\V'\to\V'}<\infty. 
\end{equation} 
Now let $u\in \F$. Rearranging the identity $(E_1)_\lambda G_\lambda^1u=u$, we obtain 
\[(I-\lambda\Lambda)G_\lambda^1u=u-\lambda(M+I)G_\lambda^1u,\]
which gives
\[G_\lambda^1u=R_\lambda(u-\lambda(M+I)G_\lambda^1u)\]
and therefore 
\[E_1G_\lambda^1u=\frac{1}{\lambda}(u-G_\lambda^1u)=R_\lambda((M+I)G_\lambda^1u-\Lambda u).\]
For any $0<\lambda<\lambda_0$, this implies that
\begin{multline}
\|E_1G_\lambda^1u\|_{\V'}\notag\\
\leq \sup_{0<\lambda<\lambda_0}\|R_\lambda\|_{\V'\to\V'}\big(\sup_{0<\lambda<\lambda_0}\|MG_\lambda^1 u\|_{\V'}+c\sup_{0<\lambda<\lambda_0} \|G_\lambda^1 u\|_{\V}+\|u\|_{\F}\big),
\end{multline}
which by \eqref{E:duality}, Remark \ref{R:supGlambdaone} and  \eqref{M4} is finite.
\end{proof}

We prove Proposition \ref{le:Glambdapurepotential}. We partially follow the strategy in the proof of \cite[Theorem 3.2]{JT}.

\begin{proof}[Proof of Proposition \ref{le:Glambdapurepotential}]
 For any $u\in \Hcal$ the set 
 \[\LL^u:=\{v\in \Hcal\ |\ v\leq u\}\] 
 is nonempty, closed and convex. The operator $P_{\LL^u}:\Hcal\rightarrow \LL^u, w\mapsto w\wedge u$ is a projection from $\Hcal$ onto $\LL^u$. Indeed, for each $w\in \Hcal$ the following characteristic inequality 
		\begin{multline}\label{inequ:projectionthm}
			(P_{\LL^u}(w)-w,v-P_{\LL^u}(w))_\Hcal\\
			=\int \limits_{\{w\leq u\}} (w-w)(v-w)\d (\nu\times m) + \int \limits_{\{w > u\}} (u-w)(v-u)\d (\nu\times m) \geq 0,\quad v\in \LL^u,
		\end{multline}
		holds, cf. \cite[Corollary I.2.1]{Show}. 
		
		Now let $u\in \F$ as in Proposition \ref{le:Glambdapurepotential}. We show that $G^1_\lambda \LL^u \subset \LL^u$ for all $\lambda>0$. Condition \eqref{ineq:ordpres}, applied to $E_1$, and \eqref{eq:euvgreater0} yield
		\begin{align}\label{inequAlambda2}
			0\leq \E_1(u, (v-u)^+)\leq \E_1(v, (v-u)^+)= \E_1(v, v-P_{\LL^u}(v)),\quad v\in \F.
		\end{align}
		Let $w\in \LL^u$ and $\lambda>0$. Since 
		\[\lambda(E_1 G^1_\lambda w, G^1_\lambda w-P_{\LL^u}(G^1_\lambda w))_\Hcal\geq 0\]
		by  \eqref{inequAlambda2}, an addition of this term gives
		\begin{align*}
			&\left(G^1_\lambda w- P_{\LL^u}(G^1_\lambda w), G^1_\lambda w- P_{\LL^u}(G^1_\lambda w)\right)_\Hcal\\
			&\leq \left(G^1_\lambda w- P_{\LL^u}(G^1_\lambda w), (E_1)_\lambda G^1_\lambda w \right)_\Hcal- \left(G^1_\lambda w- P_{\LL^u}(G^1_\lambda w),P_{\LL^u}(G^1_\lambda w)\right)_\Hcal\\
			&=\left(G^1_\lambda w- P_{\LL^u}(G^1_\lambda w), w\right)_\Hcal- \left(G^1_\lambda w- P_{\LL^u}(G^1_\lambda w),P_{\LL^u}(G^1_\lambda w)\right)_\Hcal\\
			&=-\left(P_{\LL^u}(G^1_\lambda w)-G^1_\lambda w, w-P_{\LL^u}(G^1_\lambda w)\right)_\Hcal\\
			&\leq 0.
		\end{align*}
		The last inequality is due to \eqref{inequ:projectionthm}. Consequently, $\|G^1_\lambda w- P_{\LL^u}(G^1_\lambda w)\|_\Hcal^2=0$. This implies $P_{\LL^u}(G^1_\lambda w)=G^1_\lambda w$, that is, $G^1_\lambda w\in \LL^u$. Choosing $w=u$ gives $G^1_\lambda u\in\LL^u$. This shows that 
		\[G^1_\lambda u\leq u\quad \text{for all $\lambda>0$.} \]
	    Conditions \eqref{ineq:ordpres} and \eqref{eq:euvgreater0} give
		\begin{align*}
			0\geq& \E(u, u^-)=\E_1(u,u^-)-(u,u^-)_\Hcal\geq \|u^-\|_\Hcal^2,
		\end{align*}
		so that $u$ is nonnegative. This confirms that $u$ is $\E_1$-excessive,
		as claimed in (i).	
		
		To see (ii), note first that
		\begin{align}\label{inequPureFormnegative}
			\E_1(G^1_\lambda u, G^1_\lambda u-u)=-\frac{1}{\lambda}\| u- G^1_\lambda u\|_\Hcal^2 \leq 0,\quad \lambda>0.
		\end{align}	
		Since \eqref{M3star} holds with respect to $M_1$, we have $\lim_{\lambda\to 0} G^1_\lambda u=u$ strongly in $\Hcal$ and $\lim_{\lambda\to 0} G^1_\lambda u=u$ weakly in $\V$, cf. Remark \ref{rem:Glambdastrcont}.
		An application of \eqref{inequPureFormnegative}, together with the hemicontinuity and monotonicity of $E_1$, ensures that, given $v\in \F$ and $\tau>0$,
		\begin{align*}
			\liminf_{\lambda\to 0}\E_1( G^1_{\lambda} u,v)&=\liminf_{\lambda\to 0}\frac{1}{\tau}\E_1( G^1_{\lambda} u,\tau v)\\  
			&\geq\liminf_{\lambda\to 0}\frac{1}{\tau}\E_1( G^1_{\lambda} u,G^1_{\lambda} u -(u-\tau v)) \\
			&\geq\liminf_{\lambda\to 0}\frac{1}{\tau}\E_1( (u-\tau v),G^1_{\lambda} u -(u-\tau v))\\
			&=\frac{1}{\tau}\E_1( (u-\tau v),\tau v)\\
			&=\E_1( (u-\tau v),v).
		\end{align*}
		Letting $\tau\to 0$, the last line converges to $\E_1(u,v)$.
		Using $-v\in \F$ in place of $v$, we similarly obtain $\limsup_{\lambda\to 0}\E_1( G^1_{\lambda} u,v)\leq \E_1( u,v)$ and therefore 
		\begin{equation}\label{E:desiredapprox}
		\lim_{\lambda\to 0}\E_1( G^1_{\lambda} u,v)=\E_1( u, v )
		\end{equation}
		for all $v\in \F$. Now suppose that $v\in \V$ and let $(v_n)_{n\in \mathbb{N}}\subset \F$ be such that $\lim_{n\to\infty} v_n=v$ in $\V$. 
Then, for a constant $c>0$,
\[|{}_{\V'}\langle E_1u,v_n-v\rangle_{\V}|\leq c \big(\|Mu\|_{\V'}+\|u\|_{\F}\big)\|v_n-v\|_{\V},\]
the first factor on the right-hand side being finite, and
\[|{}_{\V'}\langle E_1G^1_\lambda u,v_n-v\rangle_{\V}|\leq \sup_{0<\lambda<\lambda_0}\|E_1G_\lambda^1u\|_{\V'}\|v_n-v\|_{\V}\]
with a finite first factor by Lemma \ref{L:supest}. Thus, for $n\to\infty$ we obtain \eqref{E:desiredapprox} for all $v\in \V$,
as claimed. 
Finally, if $u\in \F$ is $\E_1$-excessive, then \eqref{E:desiredapprox} gives
		\[\E_1(u,v)=\lim_{\lambda \to 0}\E_1(G^1_{\lambda} u,v)=\lim_{\lambda\to 0}\frac{1}{\lambda}(u- G^1_{\lambda}u,v )_\Hcal\geq 0\]
		for all $v\in \V$ such that $v\geq 0$.	
\end{proof}

\begin{proof}[Proof of Theorem \ref{prop:hexc}] To see (i), it suffices to note that, by  construction, $h\in \F$ and
		\begin{align*}
			\E_1(h,v)=(\varphi, v)\geq 0,\quad v\in \V,\ v\geq 0,
		\end{align*}
		so that by Proposition \ref{le:Glambdapurepotential} the function $h$ is $\E_1$-excessive and $\M_{h}\neq \emptyset$.

	 Since $h\geq h\chi$ trivially holds, (i) implies that $h\in \M_{h\chi}\neq \emptyset$. Since $\M_h\subset \M_{h\chi}$
and by Lemma \ref{L:minimal} $e_{h\chi}$ is well defined, it follows that $h=e_h\geq e_{h\chi}$. This shows (ii).

		By item (ii) we have $h\in \{v\in \F| v\geq  e_{h\chi} \}$. Since $M_1$ satisfies \eqref{M3star}, Lemma \ref{le321} below implies that $e_{h\chi}\in \V$.
	
\end{proof}

\begin{lemma}\label{le321}
	Let $\E$ be a generalized form and assume that \eqref{M3star} is valid.
	If $u\in \Hcal$ is $\E_1$-excessive and $\{w\in \F| w\geq u\} \neq\emptyset$, then $u\in \V$.
\end{lemma}

The proof is a generalization of the proof of \cite[Lemma III.2.1 (i)]{Sta}.

\begin{proof}
	Since $u$ is $\E_1$-excessive, we have 
	\begin{align}\label{ineqGlambdapurepot}
		\E_1(G^1_\lambda u,w)=\frac{1}{\lambda}(u-G^1_\lambda u,w)_\Hcal\geq 0,\quad w\in \V,\ w\geq 0.
	\end{align}
	for all $\lambda>0$. Given $v\in \{w\in \F| w\geq u\}$ and $\lambda>0$, \eqref{inequ:Lambdauu} and \eqref{ineqGlambdapurepot} give
	\begin{align*}
		{}_{\V'}\langle M_1 G^1_{\lambda}u ,G^1_{\lambda}u-v\rangle_\V 
		&\leq {}_{\V'}\langle E_1 G^1_{\lambda}u ,G^1_{\lambda}u-v\rangle_\V +{}_{\V'}\langle \Lambda v ,G^1_{\lambda}u-v\rangle_\V\\
		&\leq \|\Lambda v \|_{\V'}(\|G^1_{\lambda}u\|_\V+\| v\|_\V)\\
		&\leq \|v\|_\F(\|G^1_{\lambda}u\|_\V+\| v\|_\V),
	\end{align*}
	that is,
	\begin{align}\label{ineqLessInfty2}
		\sup_{\lambda>0}\frac{{}_{\V'}\langle M_1 G^1_{\lambda}u ,G^1_{\lambda}u-v\rangle_\V}{\|G^1_{\lambda}u\|_\V+\| v\|_\V}\leq \|v\|_\F.
	\end{align}
	Suppose that $(\lambda_n)_{n\in \NN}\subset (0,\infty)$ is a sequence such that $\lim_{n \to \infty}\| G^1_{\lambda_n} u\|_\V= +\infty$. Then
	\begin{align*}
		&\frac{{}_{\V'}\langle M_1 G^1_{\lambda_n} u ,G^1_{\lambda_n} u-v\rangle_\V}{\|G^1_{\lambda_n} u\|_\V+\| v\|_\V}\\
		&\qquad =\left(1-\frac{\| v \|_\V}{\|G^1_{\lambda_n} u\|_\V+\| v\|_\V}\right) \frac{{}_{\V'}\langle M_1 G^1_{\lambda_n} u ,G^1_{\lambda_n} u-v\rangle_\V}{\|G^1_{\lambda_n} u\|_\V}
	\end{align*}
	goes to $+\infty$ as $n \to \infty$, note that the first factor in the last line converges to one, while the second goes to $+\infty$ by \eqref{M3star}. This contradicts \eqref{ineqLessInfty2}. Consequently 
	\[\sup_{\lambda>0}\| G^1_\lambda u\|_\V<+\infty,\]
	and by Kakutani's theorem there exist a sequence $(\lambda_n)_{n\in \NN}\subset (0,\infty)$ such that $\lim_{n\to\infty} \lambda_n=0$ and some $w\in \V$ such that 
	\[\lim_{n\to\infty}{}_{\V'}\langle v ,G^1_{\lambda_n} u\rangle_\V={}_{\V'}\langle v ,w\rangle_\V,\qquad v\in \V'.\]
	In particular,
	\[\lim_{n\to\infty}(v ,G^1_{\lambda_n} u)_\Hcal=(v ,w)_\Hcal,\qquad v\in \Hcal,\]
	which by Remark \ref{rem:Glambdastrcont} shows that $w=u$ in $\Hcal$.
\end{proof}

We provide short proofs of the statements in Lemma \ref{le:propCap}.
	\begin{proof}[Proof of Lemma \ref{le:propCap}]
	 To see (i), note first that if $U,W$ are open sets and $U\subset W$, then $\M_{h\ind_U}\supset \M_{h\ind_W}$, so that $h_U\leq h_W$ and
			$\cpct_\varphi(U)\leq \cpct_\varphi(W)$.
	For arbitrary sets $A, B$ with $A\subset B$, any open set $W$ containing $B$ also contains $A$, and therefore  
		\begin{align*}
			\cpct_\varphi(A)=\inf_{A\subset U,\: U \text{ open}}\cpct_\varphi(U)\leq \inf_{B\subset W,\: W \text{ open}}\cpct_\varphi(W)=\cpct_\varphi(B).
		\end{align*}
For (ii), we write $K:= \bigcap_{n\in \NN}K_n$ and first note that the inequality "$\leq$" is immediate from (i). For the other we may assume that $\cpct_\varphi(K)<\infty$. Given $\eps>0$, there is an open subset $U\subset I\times X$ such that $K\subset U$ and 
$\cpct_\varphi(K)+\eps\geq \cpct_\varphi(U)$. By Cantor's intersection theorem there exists an $N\in \NN$ such that $K_n \subset U$ for all $n\geq N$. Consequently,
		\begin{align*}
			\cpct_\varphi(U)\geq \inf_{K_n\subset W,\: W \text{ open}}\cpct_\varphi(W)= \cpct_\varphi(K_n),\quad n\geq N.
		\end{align*} 
		Combining, we obtain $\cpct_\varphi(K)+\eps\geq \inf_{n\geq N}\cpct_\varphi(K_n)$, and taking $\eps\to 0$ gives (ii). For (iii),
		we write $U:= \bigcup_{n\in \NN}U_n$. For each $n\in \NN$ we have $h_U\in \M_{h \ind_{U_{n+1}}}$ and $h_{U_{n+1}}\in \M_{h \ind_{U_{n}}}$, therefore $(h_{U_n})_{n\in \NN}$ is an increasing sequence, bounded from above by $h_U$. By monotonicity the pointwise 
\begin{equation}\label{E:hinfty}		
		h_\infty := \lim_{n\to \infty}h_{U_n}
\end{equation}		
exists and satisfies $h_\infty\leq h_U$. Consequently $h_\infty\in \Hcal$, and by the monotone 
convergence theorem, \eqref{E:hinfty} holds also in $\Hcal$. The function $h_\infty$ is $\E_1$-excessive, note that for all $\lambda>0$, we have 
		\begin{align*}
			G^1_\lambda h_\infty=\lim_{n\to\infty} G^1_\lambda h_{U_{n}}\leq \lim_{n\to \infty} h_{U_{n}}=h_\infty.
		\end{align*}
Moreover,
		\begin{align*}
			h_\infty=\lim_{n\to \infty}h_{U_n}\geq \lim_{n\to \infty}h \ind_{U_n}=h \ind_U,
		\end{align*}
		which means that $h_\infty\in \M_{h\ind_U}$. The minimality of $h_U$ now implies that $h_\infty=h_U$ and, as a consequence,
		\begin{align*}
			\cpct_\varphi(\bigcup_{n\in \NN}U_n)=(h_U,\varphi)_\Hcal=\lim_{n\to \infty}(h_{U_n},\varphi)_\Hcal=\sup_{n\in \NN}\cpct_\varphi(U_n).
		\end{align*}	
To see (iv), let $A\in \mathfrak{B}(I\times X)$. By the order preserving property of the resolvent,
\[\inf_{A\subset U,\: U \text{ open}} (h_U, \varphi)_\Hcal\geq  (\ind_A h,\varphi)_\Hcal= (\ind_A\varphi, G_1(\varphi))_\Hcal\geq (\ind_A\varphi, G_1(\ind_A \varphi))_\Hcal.\]
This equals 
\[\E_1(G_1(\ind_A\varphi), G_1(\ind_A \varphi))=\E(G_1(\ind_A\varphi), G_1(\ind_A \varphi))+(G_1(\ind_A\varphi), G_1(\ind_A \varphi))_\Hcal.\]
Together with \eqref{inequ:Euu}, we obtain  
\[\cpct_\varphi (A)\geq \| G_1(\ind_A \varphi)\|_\Hcal^2 \geq 0.\]
If $\cpct_\varphi (A)=0$, then $G_1(\ind_A \varphi)=0$, and by \eqref{E:zerotozero} $\ind_A \varphi=0$. Since $\varphi$ is strictly positive, $A$ must have $\nu\times m$-measure zero.
\end{proof}

\bibliographystyle{amsalpha}
\bibliography{literatur}

\end{document}